\documentclass[11pt]{article}
\usepackage[a4paper,margin=1in]{geometry}
\usepackage{amsmath,amssymb,amsthm,mathtools}
\usepackage{enumitem}
\usepackage{hyperref}
\hypersetup{
 hidelinks,
 pdftitle={Attainment of the optimal Adams--Choquard stability constant and a degree formula for small perturbations on the four-sphere},
 pdfauthor={Wenjing Chen, Shengbing Deng, and Xiaomeng Huang},
 pdfkeywords={Adams--Choquard inequality, optimal stability constant, Paneitz distance, concentration, Leray--Schauder degree}
}
\usepackage{lmodern}
\usepackage{microtype}
\usepackage{cite}

\numberwithin{equation}{section}

\newtheorem{theorem}{Theorem}[section]
\newtheorem{proposition}[theorem]{Proposition}
\newtheorem{lemma}[theorem]{Lemma}
\newtheorem{corollary}[theorem]{Corollary}

\newtheorem{remark}[theorem]{Remark}

\title{Attainment of the optimal Adams--Choquard stability constant and a degree formula for small perturbations on the four-sphere}
\author{Wenjing Chen\thanks{\texttt{wjchen@swu.edu.cn}}\ \ and
Shengbing Deng\thanks{Corresponding author. \texttt{shbdeng@swu.edu.cn}}\\
\small School of Mathematics and Statistics, Southwest University\\
\small Chongqing 400715, P.R. China\\[3pt]
Xiaomeng Huang\thanks{\texttt{hhuangxiaomeng@126.com}}\\
\small School of Mathematics and Statistics, Hubei University of Education\\
\small Wuhan 430205, P.R. China}

\date{}

\begin{document}

\maketitle

\begin{abstract}
We study the Adams--Choquard stability quotient $Q_\alpha$ on
$\mathbb S^4$ and the equation
\[
 P_4\phi+3(8-\alpha)=\kappa_\alpha Ke^\phi
 \int_{\mathbb S^4}\frac{K(\eta)e^{\phi(\eta)}}{|\xi-\eta|^\alpha}\,d\eta,
 \qquad 0<\alpha<4 .
\]
Let $d(\phi)$ be the Paneitz distance to the extremal manifold.
A maximal function estimate and a dyadic construction give
\[
 \inf_{d(\phi)=d} Q_\alpha(\phi)
 =\frac12-2\pi^2(8-\alpha)^2\frac{\log d}{d^2}+O(d^{-2})
 \quad\text{as }d\to\infty .
\]
The unrestricted infimum is attained strictly below the local
threshold $(160-12\alpha-\alpha^2)/(40(10-\alpha))$.
Every minimizing sequence
is precompact modulo conformal maps and constants.

For positive $K\in C^2$ uniformly close to one, we center the
source and use a Pohozaev identity to place all solutions on a
single normal graph. Let $K=1+\varepsilon h$ with $\varepsilon>0$
sufficiently small.
If $h\in C^2$ and $|\nabla h|+|\Delta h|>0$ everywhere, the
Leray--Schauder degree of the full solution set equals the degree
of the normalized field $\nabla h(\theta)-\Delta h(\theta)\theta$.
For Morse $h\in C^4$ we also allow critical points with $\Delta h=0$
and $P_4h\ne0$. A fourth-order logarithmic term determines the
radial sign at these points.
\end{abstract}



\section{Introduction}

Let $0<\alpha<4$ and let $K$ be bounded and positive on the round
sphere $\mathbb S^4$. Consider
\begin{equation}\label{eq:main}
 P_4\phi+3(8-\alpha)=\kappa_\alpha Ke^\phi\mathcal R_\alpha(Ke^\phi),
 \qquad P_4=(-\Delta)(-\Delta+2),
\end{equation}
where $\Delta$ is the spherical Laplacian and
\[
 \mathcal R_\alpha f(\xi)=
 \int_{\mathbb S^4}\frac{f(\eta)}{|\xi-\eta|^\alpha}\,d\eta,\qquad
 \mathcal B_\alpha(f,g)=\int_{\mathbb S^4} f\mathcal R_\alpha g\,d\xi .
\]
The distance in the kernel is chordal. Write $A=|\mathbb S^4|=8\pi^2/3$,
$d\mu=d\xi/A$, $\overline{v}=\int v\,d\mu$ and
\[
 b=\frac{8-\alpha}{2},\qquad q=\frac4b,\qquad
 \mu_0=\mathcal R_\alpha 1=\frac{2^{6-\alpha}\pi^2}{(6-\alpha)(4-\alpha)},
 \qquad \kappa_\alpha=\frac{6b}{\mu_0}.
\]
Integrating \eqref{eq:main} gives, for every weak solution in
$H^2=H^2(\mathbb S^4)$,
\begin{equation}\label{eq:mass}
 \kappa_\alpha\mathcal B_\alpha(Ke^\phi,Ke^\phi)
 =M_\alpha:=6bA=8\pi^2(8-\alpha).
\end{equation}
Write $M=M_\alpha$. For $a$ in the unit ball $B^5$, set
\begin{equation}\label{eq:bubble}
 J_a(\xi)=\left(\frac{1-|a|^2}{1-2a\cdot\xi+|a|^2}\right)^4,
 \qquad m_a=q^{-1}\log J_a .
\end{equation}
The functions $m_a$ solve \eqref{eq:main} for $K=1$.
Adding constants gives the extremal manifold
$\mathcal M_\alpha=\{c+m_a:c\in\mathbb R,\ a\in B^5\}$
of the sharp Adams--Choquard inequality. Write
\[
 \langle v,w\rangle_P=\int_{\mathbb S^4}vP_4w\,d\xi,\quad
 \|v\|_P^2=\langle v,v\rangle_P,\qquad
 d(\phi)=d_P(\phi,\mathcal M_\alpha)=\inf_{a\in B^5}\|\phi-m_a\|_P .
\]
On $H^2$ modulo constants, $\|\cdot\|_P$ is a norm. Set
\begin{equation}\label{eq:deficit}
 \mathfrak D_\alpha(\phi)=\frac12\|\phi\|_P^2+M\overline{\phi}
 -\frac M2\log\frac{\mathcal B_\alpha(e^\phi,e^\phi)}{A\mu_0},
 \qquad Q_\alpha(\phi)=\frac{\mathfrak D_\alpha(\phi)}{d(\phi)^2}
 \quad(d(\phi)>0).
\end{equation}
The sharp inequalities of Beckner and Lieb give
$\mathfrak D_\alpha\ge0$ with equality precisely on $\mathcal M_\alpha$
\cite{Beckner,Lieb83,FrankLieb}. Both the deficit and the distance
are conformally invariant.

Write
\[
 \mathcal S_\alpha(d)=\inf_{d(\phi)=d}Q_\alpha(\phi),\qquad
 c_\alpha^\star=\inf_{d>0}\mathcal S_\alpha(d).
\]
Chen and Deng \cite[Theorems 1.2 and 1.5]{ChenDengSpectrum} computed
the spectrum at a bubble. The second spherical harmonics give the
sharp local constant $\gamma_\alpha$. In
\cite[Theorems 1.1 and 1.2]{ChenDengGlobal} they proved
$0<c\le c_\alpha^\star<\gamma_\alpha$ with $c$ independent of
$\alpha$. They classified the minimizers at every sufficiently
small fixed distance.
We prove that the unrestricted infimum
$B_\alpha=c_\alpha^\star$ in \cite[Remark 1.3]{ChenDengGlobal}
is attained.

The strict comparison excludes minimizing sequences with $d\to0$.
To exclude $d\to\infty$ we estimate $\mathcal S_\alpha(d)$ on each
distance level. After moving a nearest bubble to the origin, we
bound the averages of the normalized function against every $J_a$.
A maximal function estimate and a matching construction on dyadic
scales then give the first correction to $1/2$.

For the Sobolev inequality, K\"onig \cite{Konig,KonigAttainment}
used the local threshold and the quotient for two separated bubbles.
At the exponential endpoint, Chen, Lu and Tang \cite{ChenLuTangMoser}
measured the $L^2$ distance between exponentials in the
Moser--Onofri inequality. Here we measure the Paneitz distance
between their logarithms. For related stability estimates and
moment constraints see
\cite{CarlenLogHLS,ChenLuTangHLS,GhoshKarmakar,ChangHang,SunImproved}.

\begin{theorem}\label{thm:stability}
For each $0<\alpha<4$,
\begin{equation}\label{eq:gap}
 0<c_\alpha^\star=\min_{d(\phi)>0}Q_\alpha(\phi)
 <\lim_{d\downarrow0}\mathcal S_\alpha(d)
 =\gamma_\alpha=\frac{160-12\alpha-\alpha^2}{40(10-\alpha)} .
\end{equation}
Every minimizing sequence for $c_\alpha^\star$ has a strongly
convergent subsequence in $H^2$ after conformal changes and
subtraction of constants. Every minimizer is smooth.

On $d(\phi)=d>0$ the supremum of $Q_\alpha$ is $1/2$ and is never
attained. The infimum satisfies
\begin{equation}\label{eq:far}
 d^2\big(\tfrac12-\mathcal S_\alpha(d)\big)
 =\frac{2M_\alpha}{q}\log d+O(1),\qquad d\to\infty .
\end{equation}
The remainder is bounded uniformly for $0<\alpha<4$.
\end{theorem}

\begin{remark}
A single half bubble gives a smaller coefficient.
For $a=r\theta$, $|\theta|=1$, put
$v_r=(m_a-\overline{m_a})/2$ and $d_r=d(v_r)$. Then
\begin{equation}\label{eq:half}
 d_r\to\infty,\qquad
 d_r^2\big(\tfrac12-Q_\alpha(v_r)\big)
 =M_\alpha\log d_r+O_\alpha(1),\qquad r\to1 .
\end{equation}
Here $M_\alpha<2M_\alpha/q$. To attain the leading term in
\eqref{eq:far} we superpose oscillations at dyadic scales.
Their averages against $J_a$ stay within a bounded error of the
nearest-bubble constraint, while their sum is large on a set of
fixed positive measure.
\end{remark}

The deficit and the equation are related by maximization over
constants. The energy of \eqref{eq:main} and the corresponding
compact perturbation of the identity are
\begin{align}
 \mathcal E_K(\phi)&=\tfrac12\|\phi\|_P^2+M\overline{\phi}
 -\tfrac{\kappa_\alpha}{2}\mathcal B_\alpha(Ke^\phi,Ke^\phi),
 \label{eq:energy}\\
 \mathcal F_K(\phi)&=\phi-(P_4+I)^{-1}
 [\kappa_\alpha Ke^\phi\mathcal R_\alpha(Ke^\phi)-6b+\phi].
 \label{eq:F}
\end{align}
For $\overline u=0$ put $f=Ke^u$ and
\[
 \mathcal J_{\rho,K}(u)=\tfrac12\|u\|_P^2
                   -\tfrac\rho2\log\mathcal B_\alpha(f,f),\qquad
 t_K=\tfrac12\log\frac{A\mu_0}{\mathcal B_\alpha(f,f)}.
\]
Since $\partial_t\mathcal E_K(u+t)=M-\kappa_\alpha e^{2t}
\mathcal B_\alpha(f,f)$, the maximum occurs at $t=t_K$,
with second derivative $-2M$. Thus
\[
 \mathcal E_K(u+t_K)+\tfrac M2
 =\mathcal J_{M,K}(u)+\tfrac M2\log(A\mu_0).
\]
For $K=1$ the right side is $\mathfrak D_\alpha(u)$. In particular
$\mathcal E_1(m_a)=-M/2$. For general $K$, the change
$\phi=u+t_K$ identifies solutions of \eqref{eq:main} with critical
points of $\mathcal J_{M,K}$, with inverse $u=\phi-\overline\phi$.
In \cite{ChenDengNormalizedMultibubble} we study $\mathcal J_{\rho,K}$
near $\rho=mM$, $m\ge2$, for $0<\alpha\le2$. For the Navier problem
see \cite{ChenDengMultibubble}.

A small deficit gives coordinates near a bubble by Lemma~\ref{lem:small}.
To compute the degree we need these coordinates for every solution,
without an energy bound. Conformal changes preserve $\|K-1\|_\infty$
but may enlarge $\|\nabla K\|_\infty$. We center the source
$Ke^\phi\mathcal R_\alpha(Ke^\phi)\,d\xi$. Its mass controls the tails
of the rescaled potentials. A Pohozaev identity prevents concentration
after centering. We then apply Niu's classification \cite{Niu}.
See also \cite{GluckMarasinghe,Gluck25,GluckQuantization}.

In prescribed curvature problems the tangential gradient and
Laplacian enter the degree \cite{ChangYang91,WeiXu}.
Prashanth, Santra and Sarkar \cite{PrashanthSantraSarkar} studied
the perturbed $Q$-curvature equation on $\mathbb S^4$.
For fourth-order equations with critical powers see
\cite{DjadliMOA1,DjadliMOA2,Felli,ChtiouiRigane}.

Let $h\in C^2(\mathbb S^4)$ and $g\in C(\mathbb S^4)$. Set
\[
 G_{h,g}(\theta)=\nabla h(\theta)-g(\theta)\theta\in\mathbb R^5 .
\]
The gradient is tangential. Write $m(h,\theta)$ for the Morse
index of $h$ and $\operatorname{ind}(\phi)$ for the negative index
of $\mathcal E_K''(\phi)$.

\begin{theorem}\label{thm:degree}
Fix $0<\alpha<4$. There exist $\eta_*,C>0$ such that for every
positive $K\in C^2(\mathbb S^4)$ with $\eta=\|K-1\|_\infty<\eta_*$,
each $H^2$ solution of \eqref{eq:main} has a unique nearest parameter
$a\in B^5$ and lies on the graph of Proposition~\ref{prop:graph}.
Uniformly in $a$,
\begin{equation}\label{eq:all}
 \begin{aligned}
 \|\phi-m_a\|_{H^2}+\|\phi-m_a\|_\infty
 +\mathfrak D_\alpha(\phi)^{1/2}+|\mathcal E_K(\phi)+M/2|&\le C\eta,\\
 \left|\mathcal E_K(\phi)+M/2+M\int(K-1)J_a\,d\mu\right|&\le C\eta^2 .
 \end{aligned}
\end{equation}

Let $K_\varepsilon=1+\varepsilon h$. Assume either
\begin{equation}\label{eq:nonzero}
 h\in C^2,\qquad \min_{\mathbb S^4}(|\nabla h|^2+|\Delta h|^2)>0,
\end{equation}
or
\begin{equation}\label{eq:next}
 h\in C^4\ \text{is Morse},\qquad
 (\Delta h,P_4h)\ne(0,0)\quad\text{at each critical point of }h.
\end{equation}
In \eqref{eq:nonzero} take $g=\Delta h$. In \eqref{eq:next} take
$g=\Delta h+\tau P_4h$ with $\tau>0$ fixed and sufficiently small.
There exist $\varepsilon_0>0$ and a bounded open set
$\mathcal O\subset H^2$ independent of $\varepsilon$ such that for
$0<\varepsilon<\varepsilon_0$ the full solution set is compact,
lies in $\mathcal O$ and satisfies
\begin{equation}\label{eq:degree}
 \deg_{\mathrm{LS}}(\mathcal F_{K_\varepsilon},\mathcal O,0)
 =\deg(G_{h,g}/|G_{h,g}|:\mathbb S^4\to\mathbb S^4).
\end{equation}
If $h$ is Morse, this degree equals
\begin{equation}\label{eq:sum}
 -1+\sum_{\substack{\nabla h(\theta)=0\\g(\theta)<0}}
                      (-1)^{m(h,\theta)} .
\end{equation}
In \eqref{eq:next} the sum includes the critical points with
$\Delta h<0$ and those with $\Delta h=0$ and $P_4h<0$.
Nonzero degree gives existence. If all solutions are nondegenerate,
there are finitely many and their signed sum
$\sum_\phi(-1)^{\operatorname{ind}(\phi)}$ equals \eqref{eq:degree}.
Its absolute value is a lower bound for their number.
\end{theorem}

\begin{remark}
Estimate \eqref{eq:all} alone allows $|a|\to1$, as the family $m_a$
for $K=1$ shows. Write $s=(1-|a|)/(1+|a|)$. At a Morse critical
point with $\Delta h=0$ the $s^2$ term vanishes. Under
\eqref{eq:next}, the $s^4\log(1/s)$ term involving $P_4h$ dominates
the $O(s^4)$ contribution of the normal correction.
\end{remark}

For the quadratic potentials $h$ in Corollary~\ref{cor:quadratic},
Chen and Deng
\cite[Theorem 7.1 and Corollary 7.8]{ChenDengGlobal} obtained local
uniqueness near zero, modulo constants, for the functional
\[
 \mathfrak D_\alpha(u)-\varepsilon
 \frac{\int_{\mathbb S^4} h e^{qu}\,d\xi}{\int_{\mathbb S^4} e^{qu}\,d\xi}.
\]
In \eqref{eq:main}, $K=1+\varepsilon h$ enters both factors of
$\mathcal B_\alpha(Ke^\phi,Ke^\phi)$. The compactness in
Theorem~\ref{thm:degree} removes the neighborhood restriction.

\begin{corollary}\label{cor:quadratic}
Let $D$ be an invertible real symmetric $5\times5$ matrix of trace
zero and $h(\theta)=\theta^TD\theta$. For all sufficiently small
$\varepsilon>0$, \eqref{eq:main} with $K=1+\varepsilon h$ has exactly
one solution $\phi_\varepsilon$. It is even and nondegenerate, and
\[
 \phi_\varepsilon=\varepsilon A_\alpha h+O_{H^2}(\varepsilon^2),
 \qquad
 A_\alpha=\frac{6b(1+r_2)}{120-6b(1+r_2)},\qquad
 r_2=\frac{\alpha(\alpha+2)}{(8-\alpha)(10-\alpha)} .
\]
Its index is $1+n_+(D)$ and its degree is $\operatorname{sgn}\det D$.
Here $n_+(D)$ counts positive eigenvalues with multiplicity.
\end{corollary}

Sections~\ref{sec:prelim} and~\ref{sec:stab} give the conformal
coordinates and the proof of Theorem~\ref{thm:stability}.
In Sections~\ref{sec:compact} and~\ref{sec:normal} we center the
source and construct the normal graph. Section~\ref{sec:boundary}
computes the boundary expansion. Section~\ref{sec:degree} proves
Theorem~\ref{thm:degree} and Corollary~\ref{cor:quadratic}.

\section{Conformal coordinates and the linearized equation}\label{sec:prelim}

\subsection{The two sharp inequalities}

Set $\|v\|_{H^2}^2=\|v\|_2^2+\|v\|_P^2$. Spherical norms and integrals
use $d\xi$ unless $d\mu$ is indicated. The Adams--Beckner and
Hardy--Littlewood--Sobolev inequalities \cite{Adams,Beckner,Lieb83,FrankLieb} give
\begin{align}
 \log\int e^{4(w-\overline{w})}\,d\mu
 &\le\frac{\|w\|_P^2}{8\pi^2},\label{eq:beck}\\
 \frac{\mathcal B_\alpha(f,f)}{A\mu_0}
 &\le\left(\int |f|^q\,d\mu\right)^{2/q}.
 \label{eq:hls}
\end{align}
Equality in \eqref{eq:beck} holds precisely for
$w=c+\frac14\log J_a$. The positive extremals in \eqref{eq:hls}
are the positive multiples of $J_a^{1/q}$.
Take $w=q\phi/4$ and $f=e^{\phi-\overline{\phi}}$. Since $Mq=64\pi^2$,
\begin{equation}\label{eq:comparison}
 \mathfrak D_\alpha(\phi)\ge
 \tfrac12\|\phi\|_P^2-\frac Mq
 \log\int e^{q(\phi-\overline{\phi})}\,d\mu\ge0 .
\end{equation}
The equality cases give $\{\mathfrak D_\alpha=0\}=\mathcal M_\alpha$.

\begin{lemma}\label{lem:exp}
For every $1\le p<\infty$ the map $v\mapsto e^v$ is smooth from
$H^2$ to $L^p$. Its derivatives are bounded on bounded sets.
If $v_j\rightharpoonup v$ in $H^2$, then $e^{v_j}\to e^v$ in $L^p$.
\end{lemma}

\begin{proof}
Apply \eqref{eq:beck} to $\pm pv/4$. Then
\[
 \int e^{p|v|}\,d\xi\le 2A
 \exp\left(p|\overline{v}|+\frac{p^2}{128\pi^2}\|v\|_P^2\right).
\]
For $k\ge1$ and $\|v\|_{H^2}\le R$,
\[
 \|e^v u_1\cdots u_k\|_p
 \le\|e^v\|_{2p}\prod_{i=1}^k\|u_i\|_{2pk}
 \le C_{R,p,k}\prod_{i=1}^k\|u_i\|_{H^2}.
\]
Taylor's formula with integral remainder gives the derivatives.
If $v_j\rightharpoonup v$, compact embedding gives convergence in
measure. The $2p$ estimate gives uniform integrability of $e^{pv_j}$,
so $e^{v_j}\to e^v$ in $L^p$.
\end{proof}

For $p>q$ choose $t<\infty$ with $1/q=1/p+1/t$.
Since $\|Ke^\phi\|_q\le\|K\|_p\|e^\phi\|_t$,
Lemma~\ref{lem:exp} and the bilinear HLS bound give smoothness of
$(K,\phi)\mapsto\mathcal E_K(\phi)$ on $L^p\times H^2$.
For $f=Ke^\phi$,
\begin{align}
 \mathcal E_K'(\phi)[v]&=\langle\phi,v\rangle_P+M\overline{v}
                  -\kappa_\alpha\mathcal B_\alpha(fv,f),\label{eq:first}\\
 \mathcal E_K''(\phi)[v,w]&=\langle v,w\rangle_P
 -\kappa_\alpha\{\mathcal B_\alpha(fv,fw)+\mathcal B_\alpha(fvw,f)\}.
 \label{eq:second}
\end{align}
Thus $\mathcal F_K$ is the gradient for the $H^2$ inner product.
For fixed $K\in L^\infty$, $\mathcal F_K-I$ is compact.
Indeed, the kernel integrates to $\mu_0$ in either variable, so
$\|\mathcal R_\alpha\|_{L^p\to L^p}\le\mu_0$ for $1\le p\le\infty$.
If $\phi_j\rightharpoonup\phi$ in $H^2$, then
$f_j=Ke^{\phi_j}\to f$ in $L^4$ and
$f_j\mathcal R_\alpha f_j\to f\mathcal R_\alpha f$ in $L^2$.
Use \eqref{eq:F} and the compact embedding $H^2\hookrightarrow L^2$.

\begin{lemma}\label{lem:reg}
If $K\in C^{k,\beta}$, $k\ge0$, $0<\beta<1$, then every weak solution
of \eqref{eq:main} belongs to $C^{k+4,\gamma}$ for
$0<\gamma<\min\{\beta,4-\alpha\}$. Smooth coefficients give smooth
solutions.
\end{lemma}

\begin{proof}
By Lemma~\ref{lem:exp},
$\|f\mathcal R_\alpha f\|_p\le\mu_0\|f\|_{2p}^2<\infty$ for finite $p$.
We use the elliptic estimate
\begin{equation}\label{eq:ell}
 \|u\|_{W^{4,p}}\le C_p(\|P_4u\|_p+|\overline{u}|),\qquad 1<p<\infty .
\end{equation}
Here we used the local estimates in \cite{GazzolaGrunauSweers},
compactness and $\ker P_4=\mathbb R$.
Thus $\phi\in C^{3,\gamma}$ for all $0<\gamma<1$.

For $\delta=|\xi-\xi'|\le1/4$, split the kernel difference at
$|\xi-\eta|=3\delta$. For $g\in L^\infty$,
\[
 |\mathcal R_\alpha g(\xi)-\mathcal R_\alpha g(\xi')|
 \le C\|g\|_\infty\left(\delta^{4-\alpha}
              +\delta\int_\delta^2 t^{2-\alpha}\,dt\right)
 \le C_\gamma\|g\|_\infty\delta^\gamma
\]
for $0<\gamma<\min\{1,4-\alpha\}$. Infinitesimal rotations span each
tangent space and commute with $\mathcal R_\alpha$. Applying this
estimate to rotation derivatives of order at most $j$ gives
$\|\mathcal R_\alpha g\|_{C^{j,\gamma}}\le C\|g\|_{C^j}$.
For $j=0,\ldots,k$, $f\in C^{j,\gamma}$ now gives
$f\mathcal R_\alpha f\in C^{j,\gamma}$ and
$\phi\in C^{j+4,\gamma}$ by Schauder estimates.
\end{proof}

\subsection{Covariance and the first harmonics}

Set
\begin{equation}\label{eq:tau}
 \tau_a(\xi)=\frac{(1-|a|^2)\xi-2(1-a\cdot\xi)a}{1-2a\cdot\xi+|a|^2},
 \qquad C_av=v\circ\tau_a,\qquad T_av=m_a+C_av .
\end{equation}
We have $\tau_a^{-1}=\tau_{-a}$ and $|\det D\tau_a|=J_a$.
Write $\widehat K_a=K\circ\tau_{-a}$. For $f=Ke^\phi$ set
\[
 \rho_{K,\phi}=\kappa_\alpha f\mathcal R_\alpha f,\qquad
 d\nu_{K,\phi}=\rho_{K,\phi}\,d\xi .
\]

\begin{lemma}
For $a\in B^5$,
\begin{align}
 P_4m_a&=6b(J_a-1),&
 \|m_a\|_P^2&=-2M\overline{m_a},\label{eq:pm}\\
 \|C_av\|_P&=\|v\|_P,&
 \mathcal E_K(T_av)&=\mathcal E_{\widehat K_a}(v),\label{eq:cov}\\
 e^{qT_av}&=J_a C_a(e^{qv}),&
 \rho_{K,T_av}&=J_a C_a(\rho_{\widehat K_a,v}).\label{eq:push}
\end{align}
Both $d$ and $\mathfrak D_\alpha$ are invariant under $T_a$,
rotations and addition of constants.
\end{lemma}

\begin{proof}
Put $s_a=m_a/b$. The Paneitz transformation rule
\cite{Paneitz,ChangYang95} gives
\[
 P_4 C_av=J_a C_a(P_4v),\qquad P_4s_a=6(J_a-1).
\]
Since $\int e^{4s_a}\,d\mu=1$, equality in \eqref{eq:beck} gives
$\|s_a\|_P^2=-32\pi^2\overline{s_a}$, hence \eqref{eq:pm}.
For smooth $v,w$ a change of variables gives
\[
 \langle C_av,C_aw\rangle_P=\langle v,w\rangle_P,\qquad
 \langle m_a,C_av\rangle_P
 =6b\int (J_a-1)C_av\,d\xi
 =M(\overline{v}-\overline{C_av}).
\]
Consequently
\[
 \tfrac12\|T_av\|_P^2+M\overline{T_av}
 =\tfrac12\|v\|_P^2+M\overline{v}.
\]
For the interaction, use
\[
 |\tau_a(\xi)-\tau_a(\eta)|
 =J_a(\xi)^{1/8}J_a(\eta)^{1/8}|\xi-\eta|,
 \qquad 1/q+\alpha/8=1 .
\]
For $G\in L^q$ this gives
\[
 \begin{aligned}
 \mathcal R_\alpha(J_a^{1/q}C_aG)(\xi)
 &=J_a(\xi)^{\alpha/8}
 \int\frac{G(\tau_a(\eta))J_a(\eta)}{|\tau_a(\xi)-\tau_a(\eta)|^\alpha}\,d\eta\\
 &=J_a(\xi)^{\alpha/8} C_a(\mathcal R_\alpha G)(\xi).
 \end{aligned}
\]
Take $G=\widehat K_a e^v$. Then $Ke^{T_av}=J_a^{1/q}C_aG$.
Multiplication and integration give \eqref{eq:push} and \eqref{eq:cov}.
Approximation in $H^2$ is justified by Lemma~\ref{lem:exp} and
\eqref{eq:hls}.

The relative parameter $c$ satisfies
\begin{equation}\label{eq:relative}
 T_{-a}m_p=m_c,\qquad
 1-|c|^2=\frac{(1-|a|^2)(1-|p|^2)}
                   {1-2a\cdot p+|a|^2|p|^2}.
\end{equation}
To see this, substitute \eqref{eq:tau} in $J_{-a}(J_p\circ\tau_{-a})$.
The result is $J_c$ with
\[
 c=\frac{(1-|a|^2)p-(1-2a\cdot p+|p|^2)a}
          {1-2a\cdot p+|a|^2|p|^2}.
\]
Consequently $\tau_p\circ\tau_{-a}\circ\tau_{-c}$ is conformal
with unit Jacobian, hence a rotation. Since $T_{-a}T_a$ is the identity,
$T_{-a}$ permutes the bubbles and
\[
 \|T_{-a}\phi-T_{-a}m_p\|_P=\|\phi-m_p\|_P.
\]
Taking the infimum gives invariance of $d$.
The two energy identities with $K=1$ give invariance of
$\mathfrak D_\alpha$ by \eqref{eq:deficit}.
\end{proof}

If $X$ is a conformal vector field and $K\in C^{1,\beta}$, every
solution satisfies the Kazdan--Warner identity
\begin{equation}\label{eq:kw}
 \mathcal B_\alpha((XK)e^\phi,Ke^\phi)=0,\qquad
 \int (X\log K)\,d\nu_{K,\phi}=0 .
\end{equation}
Indeed, let $\tau_t$ be its flow and $J_t$ the Jacobian.
Differentiate
$\mathcal E_K(\phi\circ\tau_t+q^{-1}\log J_t)
 =\mathcal E_{K\circ\tau_t^{-1}}(\phi)$
at zero. Lemma~\ref{lem:reg} justifies the $H^2$ variation.
The left derivative vanishes and the right derivative equals
$\kappa_\alpha\mathcal B_\alpha((XK)e^\phi,Ke^\phi)$.

Let $\mathcal H_k$ denote the degree-$k$ spherical harmonics. Define
\[
 N_0=\{z\in H^2:\int z\xi\,d\xi=0\},\qquad
 X_0=\{z\in N_0:\overline{z}=0\},\qquad
 \mathcal L_0=P_4-\kappa_\alpha(\mathcal R_\alpha+\mu_0 I).
\]
By \eqref{eq:second}, $\mathcal L_0$ represents $\mathcal E_1''(0)$
as a map into $H^{-2}$. To compare the two Hessians put
$L(v)=\mathcal B_\alpha(e^v,e^v)/(A\mu_0)$.
Since $L(0)=1$ and $L'(0)[u]=2\overline{u}$,
\[
 \mathfrak D_\alpha''(0)[u,v]
 =\mathcal E_1''(0)[u,v]+2M\overline{u}\,\overline{v}.
\]
Thus the two Hessians agree on $X_0$ and take the values $0$ and
$-2M$, respectively, on the constant function $1$.

\begin{lemma}\label{lem:inverse}
The kernel of $\mathcal L_0$ is $\mathcal H_1$. On $N_0$ it is
an isomorphism onto $N_0'$ with negative index one. Its inverse is
bounded uniformly for $0<\alpha<4$. On $X_0$,
$\mathcal E_1''(0)[v,v]\ge(4/5)\|v\|_P^2$.
\end{lemma}

\begin{proof}
Let $\lambda_k,\mu_k,\Lambda_k$ be the eigenvalues of
$P_4,\mathcal R_\alpha,\mathcal L_0$ on $\mathcal H_k$, respectively.
By \cite[Theorem 1.2]{ChenDengSpectrum},
\begin{equation}\label{eq:spec}
 \lambda_k=k(k+1)(k+2)(k+3),\qquad
 \frac{\mu_{k+1}}{\mu_k}=\frac{k+\alpha/2}{k+4-\alpha/2},\qquad
 \Lambda_k=\lambda_k-6b(1+\mu_k/\mu_0).
\end{equation}
The first two identities follow from $-\Delta=k(k+3)$ on $\mathcal H_k$
and the Funk--Hecke formula \cite{FrankLieb}. We have
$0<\mu_{k+1}/\mu_k<1$ and
\[
 6b(1+\mu_1/\mu_0)=3(8-\alpha)
 \left(1+\frac{\alpha}{8-\alpha}\right)=24=\lambda_1.
\]
Hence $\Lambda_0=-12b$, $\Lambda_1=0$ and
$\Lambda_k>\lambda_k-24\ge4\lambda_k/5$ for $k\ge2$.
For $g\in N_0'$ let $g_k$ be the $L^2$ representative of its
restriction to $\mathcal H_k$, $k\ne1$. The coefficients
$v_k=g_k/\Lambda_k$ solve the equation on each of these spaces.
Since $|\Lambda_k|\ge c(1+\lambda_k)$ with $c>0$ independent of
$\alpha$ and $k\ne1$,
\[
 \sum_{k\ne1}(1+\lambda_k)\|v_k\|_2^2
 \le C\sum_{k\ne1}\frac{\|g_k\|_2^2}{1+\lambda_k}.
\]
The right side equals $C\|g\|_{N_0'}^2$, so $\sum_{k\ne1}v_k$
is the unique solution in $N_0$. Only the constant mode is negative.
\end{proof}

For bounded $K,\phi$, \eqref{eq:second} is a bounded self-adjoint
perturbation of $P_4$ on $L^2$ with domain $H^4$, hence has compact
resolvent. For $K=1$ differentiate \eqref{eq:cov} twice in $v$ at zero.
Then
\[
 \mathcal E_1''(m_a)[C_au,C_aw]=\mathcal E_1''(0)[u,w].
\]
In particular the kernel at $m_a$ is $C_a\mathcal H_1$.
It is spanned by the parameter derivatives, since
\begin{equation}\label{eq:dm}
 (1-|a|^2)D_am_a[v]=2b\,v\cdot\tau_a .
\end{equation}

\subsection{Nearest parameters}

For $a=r\theta$, $r\ge1/2$, the identity
\[
 1-2a\cdot\xi+|a|^2=(1-r)^2+r|\xi-\theta|^2
\]
gives a uniform $L^2$ bound on $\log(1-2a\cdot\xi+|a|^2)$.
For $r<1/2$ the logarithm is bounded. Hence
\begin{equation}\label{eq:proper}
 \overline{m_a}=b\log(1-|a|^2)+O_\alpha(1),\qquad
 \|m_a\|_P\longrightarrow\infty\quad(|a|\to1).
\end{equation}
Thus the infimum defining $d(\phi)$ is attained. For a nearest
parameter $a$ set $v=T_{-a}\phi-\overline{T_{-a}\phi}$. Then
\begin{equation}\label{eq:nearest}
 v\in X_0,\qquad \|v\|_P=d(\phi),\qquad
 2\langle v,m_p\rangle_P\le\|m_p\|_P^2\quad(p\in B^5).
\end{equation}
By \eqref{eq:relative}, $p=0$ minimizes $\|v-m_p\|_P^2$.
Expansion gives the last inequality, and differentiation at $p=0$
gives $v\perp\mathcal H_1$.

\begin{lemma}\label{lem:slice}
For some $\delta>0$ the coordinates
\[
 \phi=c+T_a v,\qquad c\in\mathbb R,\quad a\in B^5,\quad
 v\in X_0,\quad \|v\|_{H^2}<\delta
\]
are one-to-one with open image and continuous inverse.
The parameter $a=\mathfrak a(\phi)$ is smooth, is the unique nearest
parameter and satisfies $d(\phi)=\|v\|_P$.
For $z=c+v$ one has
$\ker D\mathfrak a(T_a z)=C_aN_0$.
\end{lemma}

\begin{proof}
For $v\in X_0$ and $|p|$ small,
\[
 m_p=2b\,p\cdot\xi+O_{H^2}(|p|^2),\qquad
 \|v-m_p\|_P^2-\|v\|_P^2\ge(c_1-C\|v\|_P)|p|^2
\]
with $c_1>0$. On the complement of this parameter ball,
$\inf\|m_p\|_P>0$ by \eqref{eq:proper}. Thus zero is the unique
nearest parameter for small $v$. By \eqref{eq:relative} this gives
uniqueness of $a$. Taking the mean of $T_{-a}\phi$ recovers $c$ and
then $v$.

The moment map
\[
 F(a,\phi)=\int (T_{-a}\phi)(\eta)\eta\,d\eta
 =\int\phi(\xi)\tau_a(\xi)J_a(\xi)\,d\xi+\int m_{-a}(\eta)\eta\,d\eta
\]
is smooth. For $z\in N_0$, with $\phi$ held fixed in the partial derivative,
\begin{equation}\label{eq:matrix}
 (1-|a|^2)D_aF(a,T_a z)
 =-\frac{2bA}{5}I+\int z(\eta)(10\eta\eta^T-2I)\,d\eta .
\end{equation}
To compute the part independent of $z$, differentiate $F(a,m_a)=0$.
As $D_\phi F(a,\phi)[C_a y]=\int y(\eta)\eta\,d\eta$, \eqref{eq:dm}
gives
\[
 (1-|a|^2)D_aF(a,m_a)[u]
 =-2b\int\eta(\eta\cdot u)\,d\eta=-\frac{2bA}{5}u.
\]
In the remaining part $C_a z$ is fixed when the kernel
$\tau_a(\xi)J_a(\xi)$ is differentiated.
For $\eta=\tau_a(\xi)$, differentiate \eqref{eq:tau} to obtain
\[
 \begin{aligned}
 (1-|a|^2)D_a\log J_a[u]&=8\eta\cdot u,\\
 (1-|a|^2)D_a\tau_a[u]&=2(\eta+a)(\eta\cdot u)-2(1+a\cdot\eta)u .
 \end{aligned}
\]
Changing variables after differentiation leaves
\[
 \int z(\eta)\big[10\eta(\eta\cdot u)-2u
             +2a(\eta\cdot u)-2(a\cdot\eta)u\big]\,d\eta .
\]
The last two terms vanish since $\int z\eta\,d\eta=0$.
The integral in \eqref{eq:matrix} is unchanged by subtracting $\overline{z}$.
Its norm is at most $C\|z-\overline{z}\|_2=C\|v\|_2$ for $z=c+v$.

Choose $\delta$ so that $C\delta<bA/5$. Then
\begin{equation}\label{eq:matrixinverse}
 \|(D_aF(a,T_a z))^{-1}\|\le\frac{5}{bA}(1-|a|^2).
\end{equation}
The implicit function theorem gives a smooth local parameter.
By density and the chain rule, $C_a$ varies strongly continuously on
$H^2$ and has locally bounded norm. Thus $T_{-a}\phi$ varies
continuously and $\|v\|_{H^2}<\delta$ persists locally.
Uniqueness of the nearest parameter identifies the local maps
on overlaps. Implicit differentiation gives
\[
 D\mathfrak a(\phi)[C_a y]
 =-(D_aF(a,\phi))^{-1}\int y(\eta)\eta\,d\eta ,
\]
which proves the kernel identity.
\end{proof}

\section{The optimal stability constant}\label{sec:stab}

\subsection{Averages at a nearest bubble}

\begin{lemma}\label{lem:average}
For $v$ as in \eqref{eq:nearest} we have
\[
 \int e^{qv}\,d\mu\le C(1+\|v\|_P^2).
\]
Consequently, for $d=d(\phi)$,
\begin{equation}\label{eq:two}
 \frac{d^2}{2}-\frac Mq\log\big(C(1+d^2)\big)
 \le\mathfrak D_\alpha(\phi)\le\frac{d^2}{2}.
\end{equation}
Here $C$ is independent of $\alpha$. The second inequality is strict
when $d>0$.
\end{lemma}

\begin{proof}
For $0<s\le1$ put $r=(1-s)/(1+s)$ and
$A_sv(\theta)=\int vJ_{r\theta}\,d\mu$.
By \eqref{eq:pm} and \eqref{eq:nearest},
\[
 2M A_sv(\theta)=2\langle v,m_{r\theta}\rangle_P
 \le\|m_{r\theta}\|_P^2=-2M\overline{m_{r\theta}}.
\]
Since $m_{r\theta}\ge b\log s$,
\begin{equation}\label{eq:avg}
 A_sv(\theta)\le-\overline{m_{r\theta}}\le b\log(1/s).
\end{equation}

Let $B_t(\theta)$ be the geodesic ball and let $M_tv(\theta)$ be
the average of $v$ over its boundary. Write
\[
 \mathcal P f(\theta)=\sup_{0<t\le\pi}
       \frac{1}{|B_t(\theta)|}\int_{B_t(\theta)} |f|\,d\xi .
\]
The Hardy--Littlewood maximal theorem gives
$\|\mathcal P f\|_2\le C\|f\|_2$. For small balls use a finite atlas.
On larger balls the averages are bounded by $C\|f\|_1$.

First take $v$ smooth. Geodesic polar coordinates and the divergence
theorem give
\[
 |\partial B_t(\theta)|\,\partial_t M_tv(\theta)
      =\int_{B_t(\theta)}\Delta v\,d\xi .
\]
For $t\le\pi/2$ the volume to area ratio is at most $Ct$. Thus
\[
 |M_tv(\theta)-v(\theta)|\le Ct^2\mathcal P(\Delta v)(\theta).
\]
In stereographic coordinates about $\theta$, $J_{r\theta}d\mu$ becomes
\begin{equation}\label{eq:omega}
 d\omega_0(y)=\frac{16\,dy}{A(1+|y|^2)^4},\qquad
 t=2\arctan(s|y|),\quad y\in\mathbb R^4 .
\end{equation}
Indeed, put $x=\tan(t/2)\omega$. Then
$\xi\cdot\theta=(1-|x|^2)/(1+|x|^2)$ and
\[
 J_{r\theta}\,d\mu=\frac{16s^4\,dx}{A(s^2+|x|^2)^4}.
\]
Substitute $x=sy$. By \eqref{eq:omega},
$\int t^2 J_{r\theta}\,d\mu\le4s^2\int|y|^2\,d\omega_0\le Cs^2$.
On $t\ge\pi/2$ the kernel $J_{r\theta}$ is at most $Cs^4$.
Radial integration on the two regions yields
\[
 |v(\theta)-A_sv(\theta)|\le Cs^2 G(\theta),\qquad
 G=1+\mathcal P(\Delta v)+|v|+\int|v|\,d\mu .
\]
Under smooth approximation in $H^2$, the functions $G$ converge
in $L^2$ since $|\mathcal P f-\mathcal P g|\le\mathcal P(f-g)$.
Taking a subsequence gives the estimate almost everywhere for all
rational $s\in(0,1]$, hence for all $s\in(0,1]$ by continuity.

For $v$ as in \eqref{eq:nearest}, take $s=G(\theta)^{-1/2}$.
By \eqref{eq:avg} and $qb=4$,
\[
 qv(\theta)\le qb\log(1/s)+C=2\log G(\theta)+C .
\]
The maximal estimate and Poincar\'e's inequality give
\[
 \int e^{qv}\,d\mu\le C\int G^2\,d\mu
 \le C(1+\|\Delta v\|_2^2+\|v\|_2^2)
 \le C(1+\|v\|_P^2).
\]
This and \eqref{eq:comparison} give the lower bound in \eqref{eq:two}.

The probability measure
\begin{equation}\label{eq:pair}
 d\nu(\xi,\eta)=\frac{|\xi-\eta|^{-\alpha}}{A\mu_0}\,d\xi\,d\eta
\end{equation}
has marginals $\mu$. Jensen's inequality gives
$\log\int e^{v(\xi)+v(\eta)}\,d\nu\ge2\overline{v}=0$.
Equality forces $v(\xi)+v(\eta)$ to be constant almost everywhere
for product measure, hence $v=0$.
\end{proof}

\begin{lemma}\label{lem:small}
There exist $\delta_1,\tau_1,c_0,C>0$ such that
$\mathfrak D_\alpha(\phi)<\tau_1$ implies
\begin{equation}\label{eq:small}
 \phi=c+T_av,\qquad v\in X_0,\qquad
 \|v\|_{H^2}<\delta_1,\qquad
 c_0\|v\|_{H^2}^2\le\mathfrak D_\alpha(\phi)\le C\|v\|_{H^2}^2 .
\end{equation}
These coordinates are unique in this range and $d(\phi)=\|v\|_P$.
\end{lemma}

\begin{proof}
Suppose $\mathfrak D_\alpha(\phi_j)\to0$. The representatives $v_j$
in \eqref{eq:nearest} are bounded in $H^2$ by \eqref{eq:two}.
Along a subsequence $v_j\rightharpoonup v$ and $e^{v_j}\to e^v$ in
$L^q$. The logarithm in \eqref{eq:deficit} converges by HLS, so
$\mathfrak D_\alpha(v)=0$ by weak lower semicontinuity.
Passing to the limit in \eqref{eq:nearest} gives $\|v\|_P=d(v)=0$.
The means vanish, hence $v=0$ and \eqref{eq:deficit} gives
$v_j\to0$ in $H^2$.
On $X_0$, Taylor's formula and Lemma~\ref{lem:inverse} give
\begin{equation}\label{eq:taylor}
 \mathfrak D_\alpha(v)
 =\tfrac12\mathcal E_1''(0)[v,v]+O(\|v\|_{H^2}^3),\qquad
 \mathcal E_1''(0)[v,v]\ge\tfrac45\|v\|_P^2 .
\end{equation}
Choose $\delta_1<\delta$ so that the cubic error is at most
$\|v\|_P^2/5$. The preceding compactness argument gives
$\|v\|_{H^2}<\delta_1$ for sufficiently small deficit.
Lemma~\ref{lem:slice} gives uniqueness.
\end{proof}

\subsection{The least quotient at large distance}

\begin{proposition}\label{prop:far}
There are absolute constants $C,d_0>0$ such that for
$0<\alpha<4$ and $d\ge d_0$,
\[
 \left|d^2\big(\tfrac12-\mathcal S_\alpha(d)\big)
                -\frac{2M}{q}\log d\right|\le C.
\]
\end{proposition}

\begin{proof}
By \eqref{eq:two},
$d^2(1/2-\mathcal S_\alpha(d))\le(2M/q)\log d+C$ for $d\ge1$.
For the reverse bound, note that \eqref{eq:pm} gives, for $\overline v=0$,
\begin{equation}\label{eq:distdiff}
 \|v\|_P^2-d(v)^2
 =2M\sup_{0<s\le1,\ \theta\in\mathbb S^4}
      \big(A_sv(\theta)+\overline{m_{r\theta}}\big),\qquad
 r=\frac{1-s}{1+s}.
\end{equation}
By \eqref{eq:proper} and $1-r^2=4s/(1+s)^2$,
$\overline{m_{r\theta}}=b\log s+O(1)$ uniformly in $\alpha$.
Thus $A_sv\le b\log(1/s)+C$ implies $\|v\|_P^2-d(v)^2=O(1)$.

Write $t=\xi_5$ and $I=[-1/4,1/4]$. Choose smooth functions
$0\le\chi\le1$ and $\zeta\ge0$ supported in $(-1/2,1/2)$,
with $\chi=1$ on $I$ and $\int_{\mathbb R}\zeta=1$. For
$0<\delta<1/4$ define the one-periodic function
\[
 P_\delta(u)=1-\delta^{-1}\sum_{k\in\mathbb Z}
                        \zeta((u-k)/\delta).
\]
It has mean zero, satisfies $P_\delta\le1$ and equals one except
on a set of length at most $\delta$ per period. Since
$\int_0^1|P_\delta|\le2$, its periodic primitive
$U_\delta(u)=\int_0^uP_\delta(v)\,dv$ satisfies $|U_\delta|\le2$.
Also $\|P_\delta^{(i)}\|_\infty\le C\delta^{-1-i}$ for $0\le i\le2$.

Set $\delta_\ell=\delta_*(1+\ell)^{-2}$, $\ell\ge0$, with
$0<2\sum_{\ell\ge0}\delta_\ell<1/2$. For $n\ge1$ put
\[
 w_n=b(\log2)\chi(t)\sum_{j=1}^nP_{\delta_{n-j}}(2^jt),
 \qquad v_n=w_n-\overline{w_n}.
\]
The second derivative bound gives
\begin{equation}\label{eq:oscscale}
 \|v_n\|_P\le C\sum_{j=1}^n4^j\delta_{n-j}^{-3}
 \le C4^n\sum_{\ell\ge0}4^{-\ell}(1+\ell)^6\le C4^n.
\end{equation}
To bound the averages, set $Y=\chi(t)\nabla t/(1-t^2)$, extended
by zero near the poles. Since $|\nabla t|^2=1-t^2$,
\[
 \int\chi(t)P_\delta(2^jt)J_{r\theta}\,d\mu
 =-2^{-j}\int U_\delta(2^jt)
             \operatorname{div}(J_{r\theta}Y)\,d\mu .
\]
With $a=r\theta$ we have
$|\nabla\log J_a|\le8/|\xi-a|\le 8/s$. Thus the absolute value
of the integral is at most $C2^{-j}/s$, independently of $\delta$.
At $s=1$ this gives $|\overline{w_n}|\le C$. For $2^j\le1/s$
use $\chi P_\delta\le1$. Summing the remaining bounds yields
\[
 A_s v_n\le b(\log2)\sum_{1\le j\le n,\ 2^j\le1/s}1
                +C\sum_{2^j>1/s}2^{-j}/s+C
          \le b\log(1/s)+C .
\]

The same bound holds for $v=(1-\tau)v_n+\tau v_{n+1}$,
$0\le\tau\le1$. By \eqref{eq:distdiff} and \eqref{eq:oscscale},
\begin{equation}\label{eq:oscdist}
 0\le\|v\|_P^2-d(v)^2\le C,\qquad d(v)\le C4^n.
\end{equation}
The interval $I$ contains $2^{j-1}$ periods of $P_\delta(2^jt)$.
Discard the points of $I$ where any factor in $w_n$ or $w_{n+1}$
differs from one. The discarded proportion is at most
$2\sum_{\ell\ge0}\delta_\ell<1/2$.
The distribution of $t$ under $\mu$ is $\tfrac34(1-t^2)\,dt$.
Thus on a set of $\mu$-measure at least $c_1>0$, independent of
$n,\tau,\alpha$, we have
\[
 v\ge bn\log2-C .
\]
Hence $\|v_n\|_2\to\infty$, so $d(v_n)\to\infty$ by
Poincar\'e's inequality and \eqref{eq:oscdist}.
Since $d(\cdot)$ is $1$-Lipschitz in the Paneitz seminorm, these
segments realize every $d\ge d_0$ with $d_0>\sup_\alpha d(v_1)$.

Fix $v$ on such a segment with $d(v)=d$. All $\mu_k$ in
\eqref{eq:spec} are positive. Keeping the constant harmonic gives
\[
 \frac{\mathcal B_\alpha(e^v,e^v)}{A\mu_0}
 \ge\left(\int e^v\,d\mu\right)^2\ge c_1^2 e^{2bn\log2-C}.
\]
Since $d\le C4^n$ and $b/2=2/q$, we obtain
\[
 \begin{aligned}
 d^2\big(\tfrac12-\mathcal S_\alpha(d)\big)
 &\ge \tfrac M2\log\frac{\mathcal B_\alpha(e^v,e^v)}{A\mu_0}
        -\tfrac12(\|v\|_P^2-d^2)\\
 &\ge Mb n\log2-C\ge\frac{2M}{q}\log d-C .
 \end{aligned}
\]
All bounds used here are uniform since $2<b<4$ and $M=6bA$.
\end{proof}

\subsection{Half bubbles and the supremum at fixed distance}

\begin{lemma}\label{lem:upper}
The half bubbles satisfy \eqref{eq:half}.
For each $d>0$ there are $\phi_j$ with $d(\phi_j)=d$ and
$Q_\alpha(\phi_j)\to1/2$.
\end{lemma}

\begin{proof}
Let $L=\log(1/(1-r))$.
By \eqref{eq:pm} and \eqref{eq:proper},
\[
 E_r=\|v_r\|_P^2=-\tfrac M2\overline{m_a}
      =\tfrac{Mb}{2}L+O(1).
\]
We estimate the distance without assuming that zero is nearest.
For $p\in B^5$ write $T_{-p}m_a=m_c$. Integrating and using
$\overline{m_{-p}}=\overline{m_p}$ gives
$\int m_a J_p\,d\mu=\overline{m_c}-\overline{m_p}$. Hence
\[
 2\langle v_r,m_p\rangle_P-\|m_p\|_P^2
 =M(\overline{m_c}+\overline{m_p}-\overline{m_a}).
\]
By \eqref{eq:relative},
\[
 \frac{(1-|c|^2)(1-|p|^2)}{1-|a|^2}
 =\frac{(1-|p|^2)^2}{1-2a\cdot p+|a|^2|p|^2}
 \le(1+|p|)^2 .
\]
Taking the supremum over $p$ and using \eqref{eq:proper} gives
$0\le E_r-d_r^2\le C$.

Write $\delta=1-r$ and $t=|\xi-\theta|$. For $r\ge1/2$,
\[
 C^{-1}(\delta+t)^{-b}\le e^{v_r(\xi)}
                         \le C(\delta+t)^{-b}.
\]
Take $N$ with $2^{-N-1}<\delta\le2^{-N}$ and put $R_j=2^{-j}$.
Let $D_j=\{R_j/2<t\le R_j\}$ for $0\le j<N$,
$D_N=\{t\le R_N\}$ and $D_{-1}=\{t>1\}$. Write
\[
 I_{ij}=\int_{D_i}\int_{D_j}
   \frac{e^{v_r(\xi)+v_r(\eta)}}{|\xi-\eta|^\alpha}\,d\eta\,d\xi .
\]
On $D_i$ we have $c_1R_i^{-b}\le e^{v_r}\le CR_i^{-b}$ and
$c_1R_i^4\le |D_i|\le CR_i^4$. Since $|\xi-\eta|\le2R_i$ on
$D_i^2$ and $2b+\alpha=8$,
\[
 I_{ii}\ge c_1 R_i^{8-2b-\alpha}=c_1.
\]
For $i\le j\le i+1$ integrate the kernel first over
$|\xi-\eta|\le2R_i$. Its integral is bounded by $CR_i^{4-\alpha}$,
so $I_{ij}\le C$. For $j\ge i+2$ the separation is at least $R_i/4$.
Thus
\[
 I_{ij}\le CR_i^{4-b-\alpha}R_j^{4-b}
       =C2^{-(j-i)\alpha/2}.
\]
Summing for fixed $\alpha>0$ gives
\[
 c_1(N+1)\le\mathcal B_\alpha(e^{v_r},e^{v_r})
 =\sum_{i,j=-1}^N I_{ij}\le C(N+2).
\]
Now $N=L/\log 2+O(1)$ and $d_r^2=(Mb/2)L+O(1)$. Hence
\[
 d_r^2\big(\tfrac12-Q_\alpha(v_r)\big)
 =\tfrac M2\log\frac{\mathcal B_\alpha(e^{v_r},e^{v_r})}{A\mu_0}
 -\tfrac12(E_r-d_r^2)=M\log d_r+O(1).
\]

For fixed $d>0$ choose $Y_k\in\mathcal H_k$ with $\|Y_k\|_P=1$,
$k\ge3$. The quadratic Taylor polynomial of $m_p$ at $p=0$
contains only degrees zero, one and two. Thus
$|\langle dY_k,m_p\rangle_P|\le Cd|p|^3$ for $|p|$ small,
whereas $\|m_p\|_P^2\ge c_1|p|^2$. Near $|p|=1$ use
$\|m_p\|_P>2d$. On the remaining compact annulus,
$\langle Y_k,m_p\rangle_P\to0$ uniformly by weak convergence
and compactness of the family $m_p$.
Hence zero is nearest to $dY_k$ for large $k$.
Lemma~\ref{lem:exp} gives $e^{dY_k}\to1$ in $L^q$, whence
$Q_\alpha(dY_k)\to1/2$.
\end{proof}

\subsection{Minimizers and their equation}

\begin{lemma}\label{lem:stationary}
Set $c=\inf_{d(\phi)>0}Q_\alpha(\phi)$.
If $v$ is a minimizer and $c<1/2$, let
\[
 \mathcal A(v)=\{a:\|v-m_a\|_P=d(v)\},\qquad
 \rho_v=\frac{e^v\mathcal R_\alpha(e^v)}
                  {\mathcal B_\alpha(e^v,e^v)}.
\]
There is a probability measure $\lambda$ on $\mathcal A(v)$ such that
\[
 (1-2c)P_4v
 =M\left(\rho_v-\frac{1-2c}{A}
 -\frac{2c}{A}\int_{\mathcal A(v)}J_a\,d\lambda(a)\right).
\]
In particular $v$ is smooth.
\end{lemma}

\begin{proof}
If $a$ is nearest to $w$, then $\|m_a\|_P\le\|w\|_P+d(w)\le2\|w\|_P$.
By \eqref{eq:proper}, for $\|w-v\|_{H^2}\le1$ all nearest parameters
lie in a common compact subset of $B^5$. Set
\[
 F(w)=\mathfrak D_\alpha(w)-c\,d(w)^2
     =\operatorname{max}_a\{\mathfrak D_\alpha(w)-c\|w-m_a\|_P^2\}.
\]
Write $F_a(w)=\mathfrak D_\alpha(w)-c\|w-m_a\|_P^2$. For
$u\in H^2$, $t>0$ choose $a_t$ nearest to $v+tu$. For each
$a\in\mathcal A(v)$ we have
\[
 F_a(v+tu)-F_a(v)\le F(v+tu)-F(v)
 \le F_{a_t}(v+tu)-F_{a_t}(v).
\]
Every limit of $a_t$ as $t\downarrow0$ belongs to $\mathcal A(v)$.
Taylor's formula is uniform on the compact parameter set. Write
\[
 L_a[u]=\mathfrak D_\alpha'(v)[u]-2c\langle v-m_a,u\rangle_P.
\]
Dividing by $t$ and using $F(v)=0\le F(v+tu)$ gives
\[
 0\le F'_+(v;u)=\operatorname{max}_{a\in\mathcal A(v)}L_a[u]
 \qquad(u\in H^2).
\]
If zero lay outside the closed convex hull of the $L_a$ in $H^{-2}$,
strict separation would give $u\in H^2$ with
$\sup_{a\in\mathcal A(v)}L_a[u]<0$.
Thus some finite convex combinations tend to zero in $H^{-2}$.
A subsequence of the corresponding probability measures converges weakly
on $\mathcal A(v)$ to $\lambda$. Testing against each $u$ gives
\[
 \mathfrak D_\alpha'(v)[u]
 =2c\int_{\mathcal A(v)}\langle v-m_a,u\rangle_P\,d\lambda(a).
\]
By \eqref{eq:deficit} and \eqref{eq:pm},
\[
 \begin{aligned}
 \mathfrak D_\alpha'(v)[u]
 &=\langle v,u\rangle_P+M\overline{u}-M\int\rho_v u\,d\xi,\\
 \langle m_a,u\rangle_P&=M\left(\int J_a u\,d\mu-\overline{u}\right).
 \end{aligned}
\]
Substitution proves the asserted equation. All derivatives of $J_a$
are uniformly bounded for $a\in\mathcal A(v)$. Lemma~\ref{lem:exp}
gives $\rho_v\in L^p$ for every finite $p$ by the kernel bound
$\|\mathcal R_\alpha\|_{L^{2p}\to L^{2p}}\le\mu_0$.
Since $1-2c>0$, \eqref{eq:ell} gives $v\in W^{4,p}$, $1<p<\infty$.
Iterating the rotation estimates in Lemma~\ref{lem:reg} proves smoothness.
\end{proof}

\begin{proof}[Proof of Theorem~\ref{thm:stability}]
Proposition~\ref{prop:far} proves \eqref{eq:far}.
Lemmas~\ref{lem:average} and~\ref{lem:upper} give the strict upper
bound and the supremum at each distance. For small deficit,
Lemma~\ref{lem:small} gives $Q_\alpha\ge c_0$. Otherwise
\eqref{eq:two} gives
$d^2\le4(\mathfrak D_\alpha+C)\le4(1+C/\tau_1)\mathfrak D_\alpha$.
Thus $c=c_\alpha^\star>0$.

We include the local calculation of \cite{ChenDengSpectrum,ChenDengGlobal}
to derive the strict comparison directly.
Put $r_k=\mu_k/\mu_0$ and
$L_k=1/2-3b(1+r_k)/\lambda_k$ for $k\ge2$.
For $v=\sum_{k\ge2}v_k\in X_0$ the quadratic part of
\eqref{eq:taylor} divided by $\|v\|_P^2$ is
\[
 \frac{\sum_{k\ge2}L_k\lambda_k\|v_k\|_2^2}
      {\sum_{k\ge2}\lambda_k\|v_k\|_2^2}.
\]
By \eqref{eq:spec}, $L_k$ increases and $L_2=\gamma_\alpha$.
For $d=d(\phi)\to0$ take $v$ as in \eqref{eq:nearest}.
Then $\|v\|_{H^2}\le C d$ and \eqref{eq:taylor} gives
$Q_\alpha(\phi)\ge L_2-Cd$. Equality in the quadratic part holds
on $\mathcal H_2$.

For $Y=\xi_5^2-1/5$, put $S=Y(\xi)+Y(\eta)$ under \eqref{eq:pair}.
Write $\langle g\rangle=\int g\,d\mu$. Then
\[
 \int S\,d\nu=0,\quad
 \int S^2\,d\nu=2(1+r_2)\langle Y^2\rangle,\quad
 \int S^3\,d\nu=2(1+3r_2)\langle Y^3\rangle.
\]
Here $\langle Y^2\rangle=8/175$, $\langle Y^3\rangle=32/2625$
by integration against $\tfrac34(1-t^2)\,dt$ on $[-1,1]$.
Lemma~\ref{lem:slice} gives $d(tY)^2=t^2 A\lambda_2\langle Y^2\rangle$
for small $t$. Expanding $\log\int e^{tS}\,d\nu$ yields
\[
 Q_\alpha(tY)=\gamma_\alpha-
 \frac{(8-\alpha)(1+3r_2)}{900}t+O(t^2),\qquad
 r_2=\frac{\alpha(\alpha+2)}{(8-\alpha)(10-\alpha)} .
\]
For small $d>0$ choose $t=d/\|Y\|_P$. Then $d(tY)=d$ and
\[
 \gamma_\alpha-Cd\le\mathcal S_\alpha(d)
 \le Q_\alpha(tY)<\gamma_\alpha<1/2 .
\]
This proves the local limit and the strict comparison in \eqref{eq:gap}.

Let $v_j$ be a minimizing sequence normalized by \eqref{eq:nearest}.
Since $c<\gamma_\alpha$ and $\mathcal S_\alpha(d)\to1/2$ at infinity,
$d_j=d(v_j)$ stays in a compact subinterval of $(0,\infty)$.
By Lemma~\ref{lem:exp}, along a subsequence
\[
 \|v_j\|_P^2=d_j^2\to\ell>0,\quad
 v_j\rightharpoonup v\text{ in }H^2,\quad e^{v_j}\to e^v\text{ in }L^q.
\]
Each inequality in \eqref{eq:nearest} is weakly closed.
Hence $d(v)=\|v\|_P$. The logarithmic term converges by HLS, so
\[
 0=\mathfrak D_\alpha(v)-c\|v\|_P^2
    +(\tfrac12-c)(\ell-\|v\|_P^2).
\]
Both summands are nonnegative, by the definition of $c$ and weak
lower semicontinuity, respectively. Since $c<1/2$,
$\|v\|_P^2=\ell>0$. The means vanish, so $v_j\to v$ in $H^2$
and $Q_\alpha(v)=c$. Lemma~\ref{lem:stationary} gives smoothness.
\end{proof}

\section{Compactness after centering the source}\label{sec:compact}

\subsection{Stereographic projection}

Let $p=-e_5$ and
\[
 S(x)=\left(\frac{2x}{1+|x|^2},\frac{1-|x|^2}{1+|x|^2}\right),\quad
 \omega(x)=\frac{2}{1+|x|^2},\quad
 U(x)=b\log\frac{C_{\mathrm E}}{1+|x|^2},
\]
where $C_{\mathrm E}^{8-\alpha}=12(8-\alpha)(6-\alpha)(4-\alpha)/\pi^2$.
Thus $(C_{\mathrm E}/2)^{2b}=\kappa_\alpha$.
Set $k=K\circ S$ and
\[
 \mathcal X=\{U+\phi\circ S:\phi\in H^2\},\qquad
 V_f(x)=\int_{\mathbb R^4}\frac{f(y)}{|x-y|^\alpha}\,dy .
\]
We equip $\mathcal X$ with the distance induced by $H^2$ on differences
and the energy $\widetilde{\mathcal E}_k(U+\phi\circ S)=\mathcal E_K(\phi)$.

\begin{lemma}\label{lem:plane}
Let $K>0$ be $C^2$. A function $\phi\in H^2$ solves \eqref{eq:main}
if and only if $u=U+\phi\circ S$ is a distributional solution of
\begin{equation}\label{eq:R4}
 \Delta^2u=fV_f\quad\text{in }\mathbb R^4,\qquad f=ke^u .
\end{equation}
Every such solution satisfies
\begin{equation}\label{eq:volume}
 \int_{\mathbb R^4} e^{qu}\,dx
   =(C_{\mathrm E}/2)^4\int_{\mathbb S^4}e^{q\phi}\,d\xi<\infty,
 \qquad\int_{\mathbb R^4} fV_f\,dx=M
\end{equation}
and, for some constant $c$,
\[
 u(x)=-\frac1{8\pi^2}\int_{\mathbb R^4}\log|x-y|\,f(y)V_f(y)\,dy+c .
\]
In particular, with $\rho=fV_f$,
\begin{equation}\label{eq:loggrad}
 \nabla u(x)=-\frac1{8\pi^2}\int_{\mathbb R^4}
        \frac{x-y}{|x-y|^2}\rho(y)\,dy .
\end{equation}
For $K=1$ every spherical solution is $m_a$ for some $a\in B^5$.
\end{lemma}

\begin{proof}
The volume element is $\omega^4dx$, and
$|S(x)-S(y)|=\sqrt{\omega(x)\omega(y)}\,|x-y|$.
Put $F=Ke^\phi$ and $d_0=(C_{\mathrm E}/2)^b$. Then
$f(x)=d_0\omega(x)^b F(S(x))$. Since $b+\alpha/2=4$,
\[
 \begin{aligned}
 V_f(x)
 &=d_0\omega(x)^{\alpha/2}
   \int_{\mathbb R^4}\frac{\omega(y)^4F(S(y))}
                        {|S(x)-S(y)|^\alpha}\,dy\\
 &=d_0\omega(x)^{\alpha/2}\mathcal R_\alpha F(S(x)).
 \end{aligned}
\]
Since $d_0^2=\kappa_\alpha$ and $\Delta^2\log\omega=6\omega^4$,
Paneitz covariance gives
\begin{equation}\label{eq:pull}
 \Delta^2 u=\omega^4[(P_4\phi+6b)\circ S],\qquad
 fV_f=\omega^4(\rho_{K,\phi}\circ S).
\end{equation}
For $\phi\in H^2$ interpret the first identity in distributions.
Given a smooth compactly supported $\psi$ on $\mathbb R^4$, extend
$\widetilde\psi=\psi\circ S^{-1}$ by zero at $p$.
Approximation in $H^2$ and Lemma~\ref{lem:exp} give
\[
 \int_{\mathbb R^4} (u\Delta^2\psi-fV_f\psi)\,dx
 =\langle\phi,\widetilde\psi\rangle_P
   +\int_{\mathbb S^4}(6b-\rho_{K,\phi})\widetilde\psi\,d\xi.
\]
Thus \eqref{eq:main} implies \eqref{eq:R4}.

Conversely, if $u\in\mathcal X$ solves \eqref{eq:R4}, the residual
$P_4\phi+6b-\rho_{K,\phi}$ is supported at $p$. It belongs to $H^{-2}$
since $\rho_{K,\phi}\in L^2$. In a chart at $p$ the residual is a
finite sum of derivatives of the Dirac mass, with polynomial Fourier
transform $P$. If $P\ne0$ has degree $k$, its leading homogeneous
part is nonzero on an open subset of the unit sphere. Thus
$|P(\xi)|\ge c|\xi|^k$ for large $|\xi|$ in some cone, giving
\[
 \int_{\mathbb R^4}\frac{|P(\xi)|^2}{(1+|\xi|^2)^2}\,d\xi
 \ge c\int_{R_0}^\infty r^{2k-1}\,dr=\infty.
\]
Hence the residual vanishes. Equations \eqref{eq:mass} and
\eqref{eq:pull} with $bq=4$ yield \eqref{eq:volume}.

By Lemma~\ref{lem:reg} and \eqref{eq:pull},
\[
 u(x)=-2b\log|x|+O(1),\qquad 0\le\rho(x)\le C(1+|x|)^{-8}
\]
for large $|x|$, with $C$ allowed to depend on the solution.
Since $\Delta^2(-\log|x|/(8\pi^2))=\delta_0$, the difference
between $u$ and the stated logarithmic potential is entire biharmonic.
For $R=|x|\ge2$,
\[
 \int_{\mathbb R^4}\left|\log\frac{|x-y|}{R}\right|\rho(y)\,dy\le C.
\]
On $|y|\le R/2$ the logarithm is bounded. On the complement put
$y=Rz$ and use integrability of $|z|^{-8}|\log|x/R-z||$ there.
Since $M/(8\pi^2)=2b$, the difference is bounded. Its Fourier
transform is supported at zero, so it is a bounded polynomial,
hence constant.
To differentiate the potential on any compact set, split at
$|x-y|=\delta$. The local integral of $|x-y|^{-1}\rho(y)$ is at
most $C\|\rho\|_\infty\delta^3$. The derivative away from the
diagonal is integrable against $\rho$. This proves \eqref{eq:loggrad}.

For $K=1$ the solution is smooth. Put $w=(u-\frac12\log b)/b$.
Then
\[
 \Delta^2w=e^{bw}V_{e^{bw}},\qquad
 w=o(|x|^2),\qquad
 \int e^{bw}<\infty,\qquad \int e^{bw}V_{e^{bw}}=M/b .
\]
Here $2b=8-\alpha>4$. The classification in \cite{Niu} gives
$w=\log(c_1/(\delta^2+|x-\zeta|^2))$ for some $\delta,c_1>0$.
The additive constant in $u$ is fixed by \eqref{eq:R4}. Comparing
with translations and dilations of $U$, we obtain
\begin{equation}\label{eq:family}
 U_{\lambda,\zeta}(x)=b\log\frac{C_{\mathrm E}\lambda}
                      {1+\lambda^2|x-\zeta|^2},\qquad
 \lambda=1/\delta .
\end{equation}
In fact $U+m_a\circ S=U_{\lambda,\zeta}$, where
\begin{equation}\label{eq:conversion}
 \lambda=\frac{1+|a|^2+2a_5}{1-|a|^2},\qquad
 \zeta=\frac{2a'}{1+|a|^2+2a_5},\qquad a=(a',a_5).
\end{equation}
Substitute \eqref{eq:bubble} and complete the square. The inverse is
$a=(2\zeta,1-|\zeta|^2-\delta^2)/(|\zeta|^2+(1+\delta)^2)$.
This proves the last assertion.
\end{proof}

\subsection{A tail estimate and the mass identity}

After rescaling we control $\int fV_f$ directly. The next estimate
requires no bound on $\int f$.

\begin{lemma}\label{lem:tail}
Let $f\ge0$ on $\mathbb R^4$ with $m=\int fV_f<\infty$.
For every $x$ and $R>0$,
\begin{equation}\label{eq:tail}
 (2R)^{-\alpha}\left(\int_{B_R(x)} f\right)^2\le m,\qquad
 \int_{|x-y|>R}\frac{f(y)}{|x-y|^\alpha}\,dy
 \le C_\alpha\sqrt m\,R^{-\alpha/2}.
\end{equation}
Suppose $0\le f_j\le C$, $\int f_j V_{f_j}\le M$ and $f_j\to f$
locally uniformly. Then $V_{f_j}$ are uniformly bounded and converge
to $V_f$ locally uniformly. Moreover $\int fV_f\le M$.
\end{lemma}

\begin{proof}
On $B_R(x)^2$ the kernel is at least $(2R)^{-\alpha}$, proving
the first inequality. Applying it at radius $2^{k+1}R$ gives
\[
 \int_{2^kR<|x-y|\le2^{k+1}R}\frac{f(y)}{|x-y|^\alpha}\,dy
 \le (2^kR)^{-\alpha}(2^{k+2}R)^{\alpha/2}\sqrt m .
\]
Summing over $k\ge0$ gives the second inequality since $\alpha>0$.
For bounded $f$, splitting the potential at radius one yields
\[
 \|V_f\|_\infty\le C_\alpha(\|f\|_\infty+\sqrt m).
\]
Fatou's lemma on $\mathbb R^4\times\mathbb R^4$ gives
$\int fV_f\le M$. Fix $L>0$ and $R>1$. By \eqref{eq:tail},
\[
 \sup_{|x|\le L}|V_{f_j}(x)-V_f(x)|
 \le C_\alpha R^{4-\alpha}\sup_{|y|\le L+R}|f_j(y)-f(y)|
      +C_\alpha\sqrt M\,R^{-\alpha/2}.
\]
First let $j\to\infty$, then $R\to\infty$.
\end{proof}

\begin{lemma}\label{lem:pohozaev}
Let $v\in C^1(\mathbb R^4)$ be bounded above, $f=e^v$,
$\rho=fV_f$ and $0<m=\int\rho<\infty$. If $v$ satisfies
\eqref{eq:loggrad} with density $\rho$, then $m=M$.
\end{lemma}

\begin{proof}
By Lemma~\ref{lem:tail}, $V_f$ and $\rho$ are bounded.
Take $\chi\in C^\infty$ equal to one on $B_1$ and zero outside $B_2$.
Put
\[
 X_R(x)=x\chi(x/R),\qquad
 D_R(x,y)=\frac{(X_R(x)-X_R(y))\cdot(x-y)}{|x-y|^2}.
\]
Since $DX_R(x)=\chi(x/R)I+(x/R)(\nabla\chi(x/R))^T$,
$|D_R|+|\operatorname{div}X_R|\le C$ independently of $R$.
Set $I_R=\int\rho X_R\cdot\nabla v$. By \eqref{eq:loggrad},
\[
 \begin{aligned}
 I_R
 &=-\frac1{8\pi^2}\int\!\!\int
       \frac{X_R(x)\cdot(x-y)}{|x-y|^2}\rho(x)\rho(y)\,dx\,dy\\
 &=-\frac1{16\pi^2}\int\!\!\int D_R(x,y)\rho(x)\rho(y)\,dx\,dy .
 \end{aligned}
\]
Indeed $\sup_x\int |x-y|^{-1}\rho(y)\,dy\le C\|\rho\|_\infty+m$,
so Fubini's theorem applies for each fixed $R$.

We also have $I_R=\int V_f X_R\cdot\nabla f$.
For $t>0$ put $A_t(z)=(|z|^2+t^2)^{-\alpha/2}$ and
$V_t(x)=\int A_t(x-y)f(y)\,dy$. Since $0\le V_t\le V_f$ and
$X_R$ has compact support,
\[
 I_R=\lim_{t\downarrow0}\int V_t X_R\cdot\nabla f.
\]
For fixed $t$, the kernel is smooth near zero.
At infinity $|\nabla A_t(z)|\le C|z|^{-1-\alpha}$, so
\eqref{eq:tail} justifies differentiation on compact sets.
Integration by parts gives
\[
 \begin{aligned}
 \int V_t X_R\cdot\nabla f
 &=-\int fV_t\operatorname{div}X_R\\
 &\quad-\tfrac12\int\!\!\int (X_R(x)-X_R(y))\cdot
             \nabla A_t(x-y) f(x)f(y)\,dx\,dy .
 \end{aligned}
\]
Symmetrization in $x,y$ gives the cancellation
\[
 -(X_R(x)-X_R(y))\cdot\nabla A_t(x-y)
 =\alpha D_R(x,y)\frac{|x-y|^2}{|x-y|^2+t^2}A_t(x-y).
\]
This is bounded in absolute value by $C|x-y|^{-\alpha}$ even for
$3\le\alpha<4$. Letting $t\downarrow0$ by dominated convergence
and using the first formula for $I_R$, we obtain
\[
 \frac1{16\pi^2}\int\!\!\int D_R\,\rho(x)\rho(y)\,dx\,dy
 =\int\rho\,\operatorname{div}X_R
 -\frac{\alpha}{2}\int\!\!\int D_R\frac{f(x)f(y)}{|x-y|^\alpha}\,dx\,dy .
\]
As $R\to\infty$, $D_R\to1$ off the diagonal and
$\operatorname{div}X_R\to4$. Dominated convergence yields
\[
 \frac{m^2}{16\pi^2}=\left(4-\frac{\alpha}{2}\right)m.
\]
Since $m>0$, we conclude $m=8\pi^2(8-\alpha)=M$.
\end{proof}

\subsection{Compactness with zero first moment}

\begin{proposition}\label{prop:center}
Let $K_j>0$ be $C^2$ and $\|K_j-1\|_\infty\to0$.
For any solutions $\phi_j$ of \eqref{eq:main} there are parameters
$p_j\in B^5$ such that $w_j=T_{p_j}\phi_j$, $L_j=K_j\circ\tau_{p_j}$
satisfy
\[
 \int_{\mathbb S^4}\xi\,d\nu_{L_j,w_j}=0,\qquad
 w_j\longrightarrow0\quad\text{in }W^{4,t}(\mathbb S^4)
 \quad(1<t<\infty).
\]
\end{proposition}

\begin{proof}
For each $j$ put
\[
 B_j(p)=M^{-1}\int_{\mathbb S^4}\tau_{-p}(\xi)\,d\nu_{K_j,\phi_j},
 \qquad p\in B^5.
\]
As $p\to\theta\in\partial B^5$, $\tau_{-p}(\xi)\to\theta$ for
$\xi\ne-\theta$. The measure has no atoms and mass $M$, so $B_j$
extends continuously to the identity on $\partial B^5$.
If $B_j$ had no zero, $B_j/|B_j|$ would retract the closed ball
onto its boundary \cite{Hersch}. Choose $p_j$ with $B_j(p_j)=0$.
Since $L_j\circ\tau_{-p_j}=K_j$, \eqref{eq:cov} and
\eqref{eq:push} give
\[
 P_4w_j+6b=\rho_{L_j,w_j},\qquad
 \int g\,d\nu_{L_j,w_j}
 =\int g\circ\tau_{-p_j}\,d\nu_{K_j,\phi_j}
\]
for every continuous $g$. Taking $g=\xi_i$ gives the zero
moment. Also $\|L_j-1\|_\infty=\|K_j-1\|_\infty$.

Suppose along a subsequence that $H_j=\operatorname{max} w_j\to\infty$.
Rotate $w_j,L_j$ so that $w_j(e_5)=H_j$. This preserves the
zero first moment, the mass and $\|L_j-1\|_\infty$. Put
\[
 s_j=e^{-H_j/b},\qquad
 v_j(x)=U(s_jx)+w_j(S(s_jx))+b\log s_j,\qquad
 k_j(x)=L_j(S(s_jx)).
\]
Then $v_j\le v_j(0)=U(0)$. Let
$f_j=k_je^{v_j}$, $V_j=V_{f_j}$ and $\rho_j=f_jV_j$.
Before scaling put $u_j=U+w_j\circ S$ and
$F_j=(L_j\circ S)e^{u_j}$. A change of variables yields
\[
 f_j(x)=s_j^b F_j(s_jx),\qquad
 V_j(x)=s_j^{b+\alpha-4}V_{F_j}(s_jx),\qquad
 \rho_j(x)=s_j^4(F_jV_{F_j})(s_jx).
\]
Since $2b+\alpha-4=4$, \eqref{eq:pull} and \eqref{eq:loggrad}
give, for continuous $g$,
\begin{align}
 \int g(S(s_jx))\rho_j(x)\,dx&=\int g\,d\nu_{L_j,w_j},
 \qquad \int\rho_j=M,\label{eq:scaled}\\
 \nabla v_j(x)&=-\frac1{8\pi^2}\int
       \frac{x-y}{|x-y|^2}\rho_j(y)\,dy .\label{eq:scaledgrad}
\end{align}
Since $0<f_j\le C$, Lemma~\ref{lem:tail} and \eqref{eq:scaled} give
$\|V_j\|_\infty+\|\rho_j\|_\infty\le C$. Splitting
\eqref{eq:scaledgrad} at radius one yields
\[
 8\pi^2|\nabla v_j(x)|
 \le \|\rho_j\|_\infty\int_{|z|<1}|z|^{-1}\,dz+M\le C .
\]
Since $v_j(0)=U(0)$, a subsequence converges locally uniformly
to $v\le v(0)=U(0)$. Also $k_j\to1$ uniformly, so $f_j\to f=e^v$
locally uniformly. Lemma~\ref{lem:tail} gives
\[
 V_j\to V_f,\qquad \rho_j\to\rho=fV_f
 \quad\text{locally uniformly},\qquad
 m=\int_{\mathbb R^4}\rho\,dx\le M .
\]
Here $m>0$ since $f>0$. For $|x|\le L$ and $R>1$,
\[
 \begin{aligned}
 \left|\int_{\mathbb R^4}\frac{x-y}{|x-y|^2}
                   (\rho_j(y)-\rho(y))\,dy\right|
 &\le CR^3\sup_{|y|\le L+R}|\rho_j(y)-\rho(y)|+\frac{M+m}{R}.
 \end{aligned}
\]
Let $j\to\infty$ and then $R\to\infty$. The gradients converge
locally uniformly, so $v\in C^1$ satisfies \eqref{eq:loggrad}.
Lemma~\ref{lem:pohozaev} now gives $m=M$.

Choose $L$ so that $\int_{B_L}\rho>3M/4$.
For large $j$ we have
\[
 \int_{B_L}\rho_j>3M/4,\qquad
 S(s_jx)\cdot e_5=\frac{1-s_j^2|x|^2}{1+s_j^2|x|^2}>\tfrac12
 \quad (|x|\le L).
\]
Taking $g(\xi)=\xi_5$ in \eqref{eq:scaled} yields
\[
 0=\int_{\mathbb R^4}(S(s_jx)\cdot e_5)\rho_j(x)\,dx
 \ge\tfrac12\int_{B_L}\rho_j-\int_{\mathbb R^4\setminus B_L}\rho_j
 >M/8 .
\]

Thus $\sup_j\operatorname{max}w_j<\infty$, and in the original
centered coordinates
$\|\rho_{L_j,w_j}\|_\infty\le C$. Estimate \eqref{eq:ell} bounds
$w_j-\overline{w}_j$ in $W^{4,t}$ for $1<t<\infty$, hence in
$L^\infty$. The identity
\[
 e^{2\overline{w}_j}\kappa_\alpha
 \mathcal B_\alpha(L_je^{w_j-\overline{w}_j},L_je^{w_j-\overline{w}_j})=M
\]
bounds the means from both sides, since the two factors inside
$\mathcal B_\alpha$ are bounded above and away from zero.
By compact embedding, along a subsequence $w_j\to w$ and
$g_j=L_je^{w_j}\to e^w$ uniformly. Hence
\[
 \|\rho_{L_j,w_j}-\rho_{1,w}\|_\infty
 \le\kappa_\alpha\mu_0(\|g_j\|_\infty+\|e^w\|_\infty)
             \|g_j-e^w\|_\infty\to0.
\]
Passing to distributions gives $P_4w+6b=\rho_{1,w}$ and the first
moment remains zero. Apply \eqref{eq:ell} to $w_j-w$ to obtain
strong convergence in $W^{4,t}$ for every $1<t<\infty$.

By Lemma~\ref{lem:plane}, $w=m_a$, with source $6bJ_a$.
For $a\ne0$, reflection across $a\cdot\xi=0$ gives
$\int(a\cdot\xi)J_a\,d\xi>0$. The zero first moment forces $a=0$.
Every subsequence has a further subsequence with this limit,
which proves convergence of the whole sequence.
\end{proof}

\section{The normal graph and the solution set}\label{sec:normal}

\subsection{Uniform estimates on the orbit}

For $0<\delta_0<\delta$ from Lemma~\ref{lem:slice} set
\[
 \mathcal U_{\delta_0}=\{T_a z:a\in B^5,\ z\in N_0,\
                         \|z\|_{H^2}<\delta_0\}.
\]
Lemma~\ref{lem:slice} gives openness by writing $z=\overline z+v$,
$v\in X_0$. We retain the constant mode in $N_0$ since it is a
negative direction of the energy and a null direction of the deficit.

\begin{proposition}\label{prop:graph}
Choose $\delta_0>0$ sufficiently small. For $K>0$ in $L^\infty$ and
$\eta=\|K-1\|_\infty$ sufficiently small, there is for every $a\in B^5$
a unique $z_K(a)\in N_0$, $\|z_K(a)\|_{H^2}<\delta_0$, satisfying
\begin{equation}\label{eq:normal}
 \mathcal E_{\widehat K_a}'(z_K(a))[y]=0\qquad(y\in N_0).
\end{equation}
For every $1<t<\infty$,
\begin{equation}\label{eq:normalbound}
 \sup_{a\in B^5}\|z_K(a)\|_{W^{4,t}}\le C_t\eta .
\end{equation}
If $K\in C^k$ for an integer $k\ge1$, then $a\mapsto z_K(a)$ is $C^k$ into
$W^{4,t}$ on compact subsets of $B^5$.

Assume in addition that $K\in C^2$. The maps
\[
 \Phi_K(a)=T_a z_K(a),\qquad
 \Gamma_K(a)=\mathcal E_K(\Phi_K(a))=\mathcal E_{\widehat K_a}(z_K(a))
\]
are $C^2$ into $H^2$ and $\mathbb R$, respectively.
Solutions in $\mathcal U_{\delta_0}$ are exactly the functions
$\Phi_K(a)$ with $\nabla\Gamma_K(a)=0$. The parameter is unique.
At such a solution,
\begin{equation}\label{eq:ind}
 \operatorname{ind}(\Phi_K(a))=1+\operatorname{ind}(D^2\Gamma_K(a)),
 \qquad
 \ker\mathcal E_K''(\Phi_K(a))=D\Phi_K(a)\ker D^2\Gamma_K(a).
\end{equation}
\end{proposition}

\begin{proof}
Fix $p=(q+2)/2$, so $q<p<2$. For $g\in L^p$ put
$\mathfrak N(g,z)=\mathcal E_g'(z)|_{N_0}$.
This map is smooth on $L^p\times N_0$ by Lemma~\ref{lem:exp}
and \eqref{eq:first}. We have $\mathfrak N(1,0)=0$ and
$D_z\mathfrak N(1,0)=\mathcal L_0|_{N_0}$.
Lemma~\ref{lem:inverse} and the implicit function theorem give
a smooth map $Z$ on an $L^p$ ball about one with
\begin{equation}\label{eq:Z}
 \mathfrak N(g,Z(g))=0,\qquad Z(1)=0,\qquad
 \|Z(g)\|_{H^2}\le C\|g-1\|_p .
\end{equation}
On a smaller ball, the mean value theorem gives
\[
 \|D_z\mathfrak N(g,z)-\mathcal L_0\|_{\mathcal L(N_0,N_0')}
 \le C(\|g-1\|_p+\|z\|_{H^2}) .
\]
Shrink the coefficient ball and $\delta_0$ so that, for
$\|z\|_{H^2}\le\delta_0$,
\begin{equation}\label{eq:relbound}
 \|\mathcal L_0^{-1}(D_z\mathfrak N(g,z)-\mathcal L_0)\|_
       {\mathcal L(N_0)}\le\tfrac12 .
\end{equation}
Take $\|Z(g)\|_{H^2}<\delta_0/2$. Integrating \eqref{eq:relbound}
along the segment from $Z(g)$ to $z$ yields
\[
 \|\mathcal L_0^{-1}\mathfrak N(g,z)-(z-Z(g))\|_{H^2}
 \le\tfrac12\|z-Z(g)\|_{H^2}.
\]
Hence, for some $c_1>0$,
\begin{equation}\label{eq:normalgap}
 \|\mathfrak N(g,z)\|_{N_0'}\ge c_1\|z-Z(g)\|_{H^2}
 \qquad(\|z\|_{H^2}\le\delta_0).
\end{equation}
Since $\|\widehat K_a-1\|_p\le A^{1/p}\eta$,
$z_K(a)=Z(\widehat K_a)$ is the unique solution of \eqref{eq:normal}
in the closed ball, with $\|z_K(a)\|_{H^2}\le C\eta$.

Write $g=\widehat K_a$, $z=z_K(a)$ and $f=ge^z$.
The residual lies in $\mathcal H_1$. Testing against $\xi_i$ gives
\begin{equation}\label{eq:res}
 P_4z=\kappa_\alpha f\mathcal R_\alpha f-6b+\sum_{i=1}^5 b_i\xi_i,\qquad
 b_i=-\frac{5\kappa_\alpha}{A}\int \xi_i f\mathcal R_\alpha f\,d\xi .
\end{equation}
Lemma~\ref{lem:exp} gives $\|f-1\|_{2t}\le C_t\eta$.
Using $6b=\kappa_\alpha\mu_0$,
\[
 \|\kappa_\alpha f\mathcal R_\alpha f-6b\|_t
 \le C_t\|f-1\|_{2t}(1+\|f\|_{2t})\le C_t\eta .
\]
Thus $|b_i|+|\overline{z}|\le C\eta$. Apply \eqref{eq:ell}.

For $K\in C^k$, the map $a\mapsto g$ is $C^k$ into $L^\infty$
on compact subsets of $B^5$. By \eqref{eq:Z} and Lemma~\ref{lem:exp},
$z$ and $f$ depend $C^k$ on $a$ in $H^2$ and $L^{2t}$, respectively.
Thus the right side of \eqref{eq:res} is $C^k$ into $L^t$.
Inverting $P_4$ on mean-zero functions and adding $\overline z$
gives $z\in C^k(B^5;W^{4,t})$.

For $K\in C^2$, take $t=2$.
For $X_i=(\partial_{a_i}\tau_a)\circ\tau_{-a}$,
\[
 \begin{aligned}
 \partial_i(C_a z)&=C_a(z_i+X_i z),\\
 \partial_j\partial_i(C_a z)&=C_a(z_{ij}+X_i z_j+X_j z_i
                          +X_jX_i z+(\partial_jX_i)z).
 \end{aligned}
\]
The vector fields act in the space variable. The formulas follow
first for smooth functions and then by density in $H^4$.
Both right sides are continuous into $H^2$, so $\Phi_K$ is $C^2$.

Write a solution in $\mathcal U_{\delta_0}$ as $T_a z$ using
Lemma~\ref{lem:slice}. Covariance and \eqref{eq:normalgap} give
$z=z_K(a)$. On the graph $\mathfrak a(\Phi_K(a))=a$. Hence
$D\mathfrak a(\Phi_K(a))D\Phi_K(a)=I$. For $w\in H^2$ set
$u=D\mathfrak a(\Phi_K(a))[w]$. Since
$w-D\Phi_K(a)u\in\ker D\mathfrak a(\Phi_K(a))=C_aN_0$, we obtain
\begin{equation}\label{eq:split}
 H^2=D\Phi_K(a)\mathbb R^5\oplus C_a N_0 .
\end{equation}
On the first summand $\mathcal E_K'(\Phi_K(a))$ acts by
$D\Gamma_K(a)$ and on the second it vanishes. Thus $\Phi_K(a)$
solves \eqref{eq:main} precisely when $\nabla\Gamma_K(a)=0$.

At a critical point differentiate
$\mathcal E_K'(\Phi_K(a))[C_a y]=0$ for smooth $y\in N_0$.
The term containing the derivative of $C_a y$ vanishes.
By density, with $Q=\mathcal E_K''(\Phi_K(a))$,
\[
 Q[D\Phi_K(a)u,C_a y]=0,\qquad
 Q[D\Phi_K(a)u,D\Phi_K(a)v]=D^2\Gamma_K(a)[u,v].
\]
On the normal space,
\[
 Q[C_a y,C_a w]=D_z\mathfrak N(g,z)[y,w],\qquad y,w\in N_0 .
\]
Use the $H^2$ Riesz identification on $N_0$. For $0\le t\le1$ the
self-adjoint path
\[
 A_t=\mathcal L_0+t(D_z\mathfrak N(g,z)-\mathcal L_0)
\]
has $\|A_t^{-1}\|\le2\|\mathcal L_0^{-1}\|$ by \eqref{eq:relbound}.
Its negative index is constant, hence one by Lemma~\ref{lem:inverse}.
Under the bounded isomorphism in \eqref{eq:split}, $Q$ is congruent
to $D^2\Gamma_K(a)\oplus A_1$. Since $A_1$ is invertible with index
one, \eqref{eq:ind} follows.
\end{proof}

\subsection{Energy and distance to the orbit}

Keep $p=(q+2)/2$. For $g$ close to one in $L^p$ set
\[
 \mathcal E_*(g)=\mathcal E_g(Z(g)).
\]
The normal equation gives $\mathcal E_*(1)=-M/2$ and
$D\mathcal E_*(1)[H]=-\kappa_\alpha\mu_0\int H\,d\xi=-M\int H\,d\mu$.
Write
\begin{equation}\label{eq:linearF}
 \mathcal E_*(1+H)=-M/2-M\int H\,d\mu+\mathcal Q(H).
\end{equation}
On a smaller ball, Taylor's formula gives
\begin{equation}\label{eq:Q}
 |\mathcal Q(H)|\le C\|H\|_p^2,\qquad
 \|D\mathcal Q(H)\|_{(L^p)'}\le C\|H\|_p,\qquad
 \|D^2\mathcal Q(H)\|\le C.
\end{equation}
For a constant $c$ near one,
$\mathcal E_{c(1+H)}(-\log c+z)=\mathcal E_{1+H}(z)-M\log c$.
Constants belong to $N_0$. Uniqueness in \eqref{eq:Z} yields
\begin{equation}\label{eq:constantshift}
 Z(c(1+H))=-\log c+Z(1+H),\qquad
 \mathcal E_*(c(1+H))=\mathcal E_*(1+H)-M\log c .
\end{equation}

\begin{proposition}\label{prop:entry}
Fix $\delta_0$ as in Proposition~\ref{prop:graph}.
There are $\tau_0,e_*>0$ such that, for $K>0$ in $C^2$ with
$\eta=\|K-1\|_\infty$ sufficiently small, every solution satisfies
\[
 \phi\in\mathcal U_{\delta_0},\qquad
 \mathfrak D_\alpha(\phi)<\tau_0,\qquad
 \mathcal E_K(\phi)<-M/2+e_* .
\]
It has the form $\phi=\Phi_K(a)$ for a unique $a\in B^5$ and
satisfies \eqref{eq:all}.
\end{proposition}

\begin{proof}
At a solution, positivity of the kernel and \eqref{eq:mass} give
\[
 (1-\eta)^2
 \le\frac{A\mu_0}{\mathcal B_\alpha(e^\phi,e^\phi)}
 =\frac{\mathcal B_\alpha(Ke^\phi,Ke^\phi)}
        {\mathcal B_\alpha(e^\phi,e^\phi)}
 \le(1+\eta)^2.
\]
By \eqref{eq:deficit} and \eqref{eq:energy},
\begin{equation}\label{eq:window}
 M\log(1-\eta)\le
 \mathfrak D_\alpha(\phi)-\mathcal E_K(\phi)-M/2
 \le M\log(1+\eta).
\end{equation}
Choose $\tau_0\le\tau_1$ small and set $e_*=\tau_0/2$.
If $\mathcal E_K(\phi)<-M/2+e_*$ and $M|\log(1-\eta)|<\tau_0/4$,
then $\mathfrak D_\alpha(\phi)<\tau_0$.

Whenever $\mathfrak D_\alpha(\phi)<\tau_0$, write $\phi=T_a(c+v)$
as in \eqref{eq:small}. By covariance and the mass identity,
\[
 Mc=\mathcal E_K(\phi)+M/2-\tfrac12\|v\|_P^2 .
\]
Thus \eqref{eq:window} and \eqref{eq:small} give
\[
 |c|\le C(\eta+\mathfrak D_\alpha(\phi)),\qquad
 \|c+v\|_{H^2}\le C(\eta+\mathfrak D_\alpha(\phi)^{1/2})<\delta_0
\]
for small $\tau_0$ and $\eta$. This puts $\phi$ in the tube.

In fact all solutions have deficit below $\tau_0$ for small $\eta$.
Otherwise take $K_j\to1$ uniformly and solutions with
$\mathfrak D_\alpha(\phi_j)\ge\tau_0$. By Proposition~\ref{prop:center},
$T_{p_j}\phi_j\to0$ in $H^2$ for suitable $p_j$. Then
$\mathfrak D_\alpha(\phi_j)=\mathfrak D_\alpha(T_{p_j}\phi_j)\to0$,
a contradiction.

Proposition~\ref{prop:graph} gives $\phi=T_a z$ for a unique $a$,
with $z=z_K(a)$.
Taylor's formula at zero, covariance and \eqref{eq:normalbound} yield
\[
 \begin{aligned}
 \mathfrak D_\alpha(\phi)&=\mathfrak D_\alpha(z)\le C\eta^2,\qquad
 \|\phi-m_a\|_\infty=\|z\|_\infty\le C\eta,\\
 \|\phi-m_a\|_{H^2}^2&=\|C_a z\|_{H^2}^2
 \le A\|z\|_\infty^2+\|z\|_P^2\le C\eta^2.
 \end{aligned}
\]
In particular \eqref{eq:window} gives $\mathcal E_K(\phi)<-M/2+e_*$
once $C\eta^2<\tau_0/4$. Finally, for $H=\widehat K_a-1$,
$\|H\|_p\le A^{1/p}\eta$ and \eqref{eq:linearF}--\eqref{eq:Q} give
\[
 \mathcal E_K(\phi)=\mathcal E_*(1+H)
 =-M/2-M\int(K-1)J_a\,d\mu+O(\eta^2)
\]
uniformly in $a$. This proves \eqref{eq:all}.
\end{proof}

\begin{theorem}\label{thm:quant}
Let $K_j>0$ in $C^2$ tend to one uniformly and let $\phi_j$ be any
solutions. After a subsequence, either
$\phi_j\to m_{a_\infty}$ in $H^2$ for some $a_\infty\in B^5$, or
there is $\theta\in\mathbb S^4$ such that
\begin{equation}\label{eq:concentration}
 e^{q\phi_j}d\xi\rightharpoonup A\delta_\theta,\qquad
 \nu_{K_j,\phi_j}\rightharpoonup M\delta_\theta .
\end{equation}
In the latter case, for $1<t<\infty$ and $0<\gamma<1$,
\[
 \phi_j-\overline{\phi}_j\longrightarrow M G_P(\cdot,\theta)
 \quad\text{in }W^{4,t}_{\mathrm{loc}}\text{ and }C^{3,\gamma}_{\mathrm{loc}}
       \text{ on }\mathbb S^4\setminus\{\theta\}.
\]
Here $P_4G_P(\cdot,\theta)=\delta_\theta-1/A$ and $\overline{G_P}=0$.
For $K_j=1+\varepsilon_jh$ with fixed $h\in C^2$ and
$\varepsilon_j\ne0$, concentration at $\theta$ requires
\begin{equation}\label{eq:necessary}
 \nabla h(\theta)=0,\qquad \Delta h(\theta)=0.
\end{equation}
\end{theorem}

\begin{proof}
By Proposition~\ref{prop:entry} and \eqref{eq:normalbound},
$\phi_j=T_{a_j}z_j$ with $\|z_j\|_\infty+\|z_j\|_{H^2}\to0$.
Pass to a subsequence with $a_j\to a_\infty\in\overline{B^5}$.
If $|a_\infty|<1$, \eqref{eq:all} gives
$\phi_j\to m_{a_\infty}$ in $H^2$. Suppose $a_\infty=\theta\in\mathbb S^4$.
Since $\tau_{-a_j}(\eta)\to\theta$ except at $-\theta$,
$J_{a_j}d\xi\rightharpoonup A\delta_\theta$.
Uniform convergence of the pulled-back coefficients and
\eqref{eq:push} give
\[
 e^{q\phi_j}=J_{a_j}(1+o(1)),\qquad
 \rho_{K_j,\phi_j}=J_{a_j}(6b+o(1))
\]
with uniform errors in parentheses. This proves \eqref{eq:concentration}.

Away from $\theta$, $\log(1-2a_j\cdot\xi+|a_j|^2)$ tends smoothly
to $2\log|\xi-\theta|$. It also converges in $L^1$ since the logarithms
are bounded in $L^2$ by the estimate preceding \eqref{eq:proper}.
Thus $m_{a_j}-\overline{m_{a_j}}$ converges in $L^1$ and locally
smoothly off $\theta$ to the mean-zero part of $-2b\log|\xi-\theta|$.
By \eqref{eq:pm} this limit is $MG_P(\cdot,\theta)$.
The remaining centered term is $o(1)$ in $L^\infty$.
Since $\rho_{K_j,\phi_j}\to0$ locally uniformly off $\theta$,
interior estimates for the difference give $W^{4,t}_{\mathrm{loc}}$
convergence. Take $t>4/(1-\gamma)$ for the last embedding.

For \eqref{eq:necessary}, assume $h\ne0$, so $\varepsilon_j\to0$.
Write $a_j=r_j\theta_j$ and $s_j=(1-r_j)/(1+r_j)$.
Both derivatives of $\Gamma_{K_j}$ vanish at $(s_j,\theta_j)$.
By \eqref{eq:components} in Proposition~\ref{prop:edge} below,
\[
 0=\frac{\nabla h(\theta_j)}{K_j(\theta_j)}+o(1),\qquad
 0=\frac{2\Delta h(\theta_j)}{K_j(\theta_j)}+o(1)+O(|\varepsilon_j|).
\]
Let $j\to\infty$. For $h=0$ the conditions hold identically.
\end{proof}

\subsection{Interior branches}

Put $\mathcal H_h(a)=\int hJ_a\,d\xi$.
Call $a_*$ stable if it is the only critical point of $\mathcal H_h$
in a closed ball $\overline D\subset B^5$ centered at $a_*$ and
$\deg_{\mathrm B}(\nabla\mathcal H_h,D,0)\ne0$.

\begin{theorem}\label{thm:branch}
Let $h\in C^2$. Fix a stable critical point $a_*$ and its isolating
ball $D$. There is $\varepsilon_D>0$ such that for each
$0<\varepsilon<\varepsilon_D$ equation \eqref{eq:main} with
$K_\varepsilon=1+\varepsilon h$ has a solution of the form
\[
 \phi_\varepsilon=m_{a_\varepsilon}+w_\varepsilon,\qquad
 a_\varepsilon\to a_*,\quad \|w_\varepsilon\|_{H^2}\le C\varepsilon .
\]
For any fixed finite collection of distinct stable points the
corresponding solutions are distinct for all small $\varepsilon>0$.
If $D^2\mathcal H_h(a_*)$ is invertible, there is a unique $C^1$
branch near $m_{a_*}$, $a_\varepsilon=a_*+O(\varepsilon)$, and
the solutions are nondegenerate with
\begin{equation}\label{eq:branch}
 \operatorname{ind}(\phi_\varepsilon)=1+
          \operatorname{ind}(-D^2\mathcal H_h(a_*)).
\end{equation}
In this case uniqueness holds in a fixed $H^2$ neighborhood of
$\{m_a:a\in D_0\}$ for some ball $a_*\in D_0\Subset D$.
\end{theorem}

\begin{proof}
Write $\Gamma_\varepsilon=\Gamma_{K_\varepsilon}$.
On $\overline D$ the map $a\mapsto H_a=h\circ\tau_{-a}$ is $C^2$
into $L^p$. By \eqref{eq:linearF},
\begin{equation}\label{eq:interior}
 \Gamma_\varepsilon(a)=-M/2-\varepsilon\kappa_\alpha\mu_0
       \mathcal H_h(a)+\varepsilon^2 R(\varepsilon,a),\qquad
 \|R(\varepsilon,\cdot)\|_{C^2(\overline D)}\le C_D .
\end{equation}
Here $R=\int_0^1(1-t)D^2\mathcal E_*(1+t\varepsilon H_a)[H_a,H_a]\,dt$.
The scaled gradient
$-(\varepsilon\kappa_\alpha\mu_0)^{-1}\nabla\Gamma_\varepsilon$
extends $C^1$ through $\varepsilon=0$ with value $\nabla\mathcal H_h$.
Its degree on $D$ is therefore nonzero for small $\varepsilon>0$.
Every limit of its zeros in $\overline D$ is critical for $\mathcal H_h$,
hence equals $a_*$. Proposition~\ref{prop:graph} gives the solutions.
For finitely many stable points shrink the balls by excision until
they are disjoint, then take the minimum of the thresholds.

At a nondegenerate point the implicit function theorem gives the
unique curve $a_\varepsilon=a_*+O(\varepsilon)$ in a smaller ball.
There are no other zeros in $D$ since $|\nabla\mathcal H_h|$ is
bounded away from zero on the remaining closed annulus.
Proposition~\ref{prop:graph} applies jointly to $a,\varepsilon$.
The open subset of the tube with $\mathfrak a(\phi)\in D$
contains the compact set $\{m_a:a\in\overline{D_0}\}$ and hence a fixed
neighborhood of it. Since $\mathcal H_h$ is smooth by differentiation
of $J_a$, \eqref{eq:interior} gives
\[
 D^2\Gamma_\varepsilon(a_\varepsilon)=
 -\varepsilon\kappa_\alpha\mu_0 D^2\mathcal H_h(a_*)+O(\varepsilon^2).
\]
Apply \eqref{eq:ind}.
\end{proof}

\begin{remark}
For a branch converging to $m_a$, \eqref{eq:kw} gives
$\int (Xh)J_a\,d\xi=0$ after division by $\varepsilon$.
These identities are equivalent to $\nabla\mathcal H_h(a)=0$.
Indeed, for $u\in\mathbb R^5$ let $X_{a,u}$ be the velocity at zero
of the conformal curve $\tau_{-(a+tu)}\circ\tau_a$.
Since $\mathcal H_h(a)=\int h\circ\tau_{-a}\,d\xi$,
\[
 D\mathcal H_h(a)[u]=\int (X_{a,u}h)J_a\,d\xi .
\]
Conversely, pushing $J_a\,d\xi$ forward by the flow of $X$ gives
$J_{a(t)}\,d\xi$ for a smooth parameter curve through $a$.
Differentiating $\mathcal H_h(a(t))$ proves the reverse implication.
\end{remark}

\section{The reduced energy near concentration}\label{sec:boundary}

For $s>0$ near zero write
\[
 r=\frac{1-s}{1+s},\qquad a=r\theta,\qquad
 \Gamma_K(s,\theta)=\Gamma_K(r\theta).
\]
Cover $\mathbb S^4$ by finitely many charts with smooth rotations
$R_\theta e_5=\theta$ and bounded derivatives. Since
$\tau_{-re_5}S(y)=S(sy)$,
\begin{equation}\label{eq:rot}
 g(S(y))=(\widehat K_a\circ R_\theta)(S(y))=K(R_\theta S(sy)).
\end{equation}
Rotation invariance of $N_0$ and uniqueness give
$Z(g)=z_K(a)\circ R_\theta$. Thus $\Gamma_K=\mathcal E_*(g)$
in every frame.

\subsection{The conformal average}

For $0<s<1/2$ put $L(s)=\log(1/s)$ and
\[
 B_h(s,\theta)=\int hJ_{r\theta}\,d\mu,\qquad
 E_h=B_h-h-s^2\Delta h.
\]

\begin{lemma}\label{lem:mom}
If $h\in C^2$, then $B_h$ extends $C^2$ to $s=0$, with
\[
 B_h(0,\theta)=h(\theta),\qquad
 \partial_s B_h(0,\theta)=0,\qquad
 \partial_{ss} B_h(0,\theta)=2\Delta h(\theta).
\]
If $h\in C^4$, then, uniformly in $\theta$,
\begin{equation}\label{eq:mom}
 \partial_s^j E_h
 =c_j s^{4-j} L(s)P_4h+o(s^{4-j}L(s)),\qquad
 (c_0,c_1,c_2)=(1,4,12),\quad j=0,1,2.
\end{equation}
Moreover,
\[
 \sum_{j=0}^2 s^j|\partial_s^j E_h|\le C\|h\|_{C^4}s^4L(s),
 \qquad |\nabla_\theta E_h|\le C\|h\|_{C^4}s^3 .
\]
\end{lemma}

\begin{proof}
Set $F_\theta(x)=h(R_\theta S(x))$. By \eqref{eq:omega}
and \eqref{eq:rot},
\[
 B_h=\int_{\mathbb R^4}F_\theta(sy)\,d\omega_0(y),\qquad
 \int y_i\,d\omega_0=0,\qquad
 \int y_i y_j\,d\omega_0=\tfrac12\delta_{ij}.
\]
The radial density $12u^3/(1+u^2)^4$ has second moment two. In an orthonormal frame at $\theta$,
$DF_\theta(0)=2\nabla h(\theta)$ and
$D^2F_\theta(0)=4D^2h(\theta)$. All derivatives of $F_\theta(sy)$
of total order at most two in $(s,\theta)$ are bounded by
$C\|h\|_{C^2}(1+|y|^2)$. Differentiation under the integral proves
the first assertion.

Suppose $h\in C^4$. Denote by $f_\theta(u)$ the average of
$F_\theta(u\omega)$ over $\omega\in\mathbb S^3$.
The second and fourth directional moments are
$\delta_{ij}/4$ and
$(\delta_{ij}\delta_{kl}+\delta_{ik}\delta_{jl}+
\delta_{il}\delta_{jk})/24$. Hence
\[
 \begin{aligned}
 f_\theta(u)
 &=F_\theta(0)+\tfrac18 u^2\Delta_x F_\theta(0)
            +\tfrac1{192}u^4\Delta_x^2 F_\theta(0)+o(u^4)\\
 &=h(\theta)+\tfrac12 u^2\Delta h(\theta)
            +\tfrac1{12}u^4 P_4h(\theta)+o(u^4).
 \end{aligned}
\]
Here Paneitz covariance gives $\Delta_x^2 F_\theta(0)=2^4 P_4h(\theta)$.

Write $e_\theta(u)=f_\theta(u)-h(\theta)-u^2\Delta h(\theta)/2$.
Apply Taylor's formula separately to $f_\theta,f_\theta',f_\theta''$.
For $0<u<\delta<1$,
\[
 \left|e_\theta^{(j)}(u)-\tfrac{c_j}{12}u^{4-j}P_4h(\theta)\right|
 \le \omega_h(\delta)u^{4-j},\qquad \omega_h(\delta)\to0 .
\]
The modulus is uniform on the finite family of charts.
Differentiation under the integral gives
\[
 \partial_s^j E_h=12\int_0^\infty e_\theta^{(j)}(su)
                    \frac{u^{3+j}}{(1+u^2)^4}\,du .
\]
On $u<\delta/s$ use
\[
 \int_0^{\delta/s}\frac{u^7}{(1+u^2)^4}\,du
   =L(s)+O_\delta(1).
\]
The error there is at most $C\omega_h(\delta)s^{4-j}(1+L(s))$.
For $u\ge\delta/s$ use
$|e_\theta^{(j)}(su)|\le C_\delta\|h\|_{C^4}(su)^{2-j}$.
The tail is bounded by
$C_{\delta,h}s^{2-j}\int_{\delta/s}^\infty u^{-3}\,du
=O_{\delta,h}(s^{4-j})$.
Let $s\downarrow0$ and then $\delta\downarrow0$. This gives
\eqref{eq:mom}. The same split at $1/s$ gives the stated bounds
with $\|h\|_{C^4}$. For a tangential derivative expand
$\partial_{\theta_i}F_\theta$ to degree two. The remainder is at most
$C\|h\|_{C^4}|x|^3$, and $\int|y|^3\,d\omega_0<\infty$.
\end{proof}

\subsection{The normal correction}

Let $K$ satisfy the hypotheses of Proposition~\ref{prop:graph} with
$K\in C^2$. Use $g$ from \eqref{eq:rot} and put
\[
 c=K(\theta),\quad H=g/c-1,\quad B_0=\|K-1\|_{C^2},
 \qquad p=(q+2)/2.
\]
We need $p>q$ in \eqref{eq:Z} and $p<2$ for
$|y|^2\in L^p(d\omega_0)$.

\begin{lemma}\label{lem:profile}
The map $(s,\theta)\mapsto H$ extends $C^2$ to $s=0$ with values
in $L^p$. In each chart,
\begin{equation}\label{eq:H}
 \begin{aligned}
 \|H\|_p+s\|H_s\|_p
   &\le C(s|\nabla K(\theta)|+s^2 B_0),\\
 \|H_{ss}\|_p&\le C B_0,\qquad
 \|\nabla_\theta H\|_p\le Cs(B_0+B_0^2).
 \end{aligned}
\end{equation}
In particular
\[
 \|Z(g)+\log c\|_{H^2}\le C(s|\nabla K(\theta)|+s^2B_0),\qquad
 \|\nabla_\theta(Z(g)+\log c)\|_{H^2}\le Cs(B_0+B_0^2).
\]
\end{lemma}

\begin{proof}
Set $F_\theta(x)=K(R_\theta S(x))$. Then
\[
 H(S(y))=\frac{F_\theta(sy)-F_\theta(0)}{c},\quad
 H_s(S(y))=\frac{DF_\theta(sy)[y]}{c},\quad
 H_{ss}(S(y))=\frac{D^2F_\theta(sy)[y,y]}{c}.
\]
Here $|DF_\theta(0)|=2|\nabla K(\theta)|$,
$\|D^2F_\theta\|_\infty\le CB_0$ and $1/2<c<3/2$.
Taylor's formula gives
\[
 |H|+s|H_s|\le C(s|y||\nabla K(\theta)|+s^2|y|^2 B_0).
\]
For $\partial_{\theta_i}H$, bound the derivative of the numerator by
$CB_0s|y|$ and that of $1/c$ by $CB_0$. For derivatives up to order
two the bound $C_K(1+|y|^2)$ suffices. Since
\[
 \int |y|^{2p}\,d\omega_0=12\int_0^\infty
                 \frac{u^{3+2p}}{(1+u^2)^4}\,du<\infty,
\]
dominated convergence gives the extension and \eqref{eq:H}.
Now $Z(g)+\log c=Z(1+H)$ by \eqref{eq:constantshift}.
Use \eqref{eq:Z} and the local bound on $DZ$.
\end{proof}

\subsection{Radial and tangential derivatives}

\begin{proposition}\label{prop:edge}
For $K\in C^2$ as above, $\Gamma_K$ extends $C^2$ to $s=0$ and
\[
 \Gamma_K(0,\theta)=-M/2-M\log c,\qquad
 \partial_s\Gamma_K(0,\theta)=0 .
\]
If $\nabla K(\theta)=0$, then $\partial_{ss}\Gamma_K(0,\theta)
=-2M\Delta K(\theta)/c$. At such a point, for $K\in C^4$,
\begin{equation}\label{eq:edgefour}
 \Gamma_K(s,\theta)=-M/2-M\log c
 -\frac M c\big(s^2\Delta K(\theta)+s^4L(s)P_4K(\theta)\big)
 +o(s^4L(s)).
\end{equation}

Let $K_\varepsilon=1+\varepsilon h$ and $c=1+\varepsilon h(\theta)$.
For fixed $h\in C^2$ and $0<|\varepsilon|<\varepsilon_0$,
\begin{equation}\label{eq:components}
 \begin{aligned}
 -\frac{\nabla_\theta\Gamma_\varepsilon}{M\varepsilon}
   &=\frac{\nabla h}{c}+o(1),\\
 -\frac{\partial_s\Gamma_\varepsilon}{M\varepsilon s}
   &=\frac{2\Delta h}{c}+o(1)+O(|\varepsilon|).
 \end{aligned}
\end{equation}
For $h\in C^4$ the tangential error is $O(s^2)$. Wherever
$|\nabla h(\theta)|\le C_0s^2$ we also have
\begin{equation}\label{eq:fourgrad}
 -\frac{\partial_s\Gamma_\varepsilon}{M\varepsilon}
 =\frac{2s\Delta h+4s^3L(s)P_4h}{c}
    +o(s^3L(s))+O(|\varepsilon|s^3).
\end{equation}
The remainders as $s\downarrow0$ are uniform in $\theta$ and
$\varepsilon$ on the indicated sets.
\end{proposition}

\begin{proof}
By \eqref{eq:linearF} and \eqref{eq:constantshift},
\begin{equation}\label{eq:scalar}
 \Gamma_K=-M/2-M\log c-M\frac{B_K-c}{c}+\mathcal Q(H).
\end{equation}
Here $\int H\,d\mu=(B_K-c)/c$ by \eqref{eq:rot}.
Lemmas~\ref{lem:mom} and~\ref{lem:profile} give the $C^2$ extension.
At $s=0$ we have $H=0$ and $D\mathcal Q(0)=0$.
If $\nabla K(\theta)=0$, then $\|H\|_p\le C_Ks^2$ by \eqref{eq:H}.
By \eqref{eq:Q}, $\mathcal Q(H)=O_K(s^4)$, so only $B_K-c$
contributes to the second derivative at zero and, for $K\in C^4$,
to the logarithmic term in \eqref{eq:edgefour}.

For $K=K_\varepsilon$, put $T=s|\nabla h(\theta)|+s^2$.
Equations \eqref{eq:H} and \eqref{eq:Q} yield
\begin{equation}\label{eq:rem}
 \begin{aligned}
 |\mathcal Q(H)|+s|\partial_s\mathcal Q(H)|
      +s^2|\partial_{ss}\mathcal Q(H)|&\le C\varepsilon^2 T^2,\\
 |\nabla_\theta\mathcal Q(H)|&\le C\varepsilon^2sT .
 \end{aligned}
\end{equation}
In fact, $s^2\le T$ and
\[
 s^2|\partial_{ss}\mathcal Q(H)|
 \le Cs^2\big(\|H_s\|_p^2+\|H\|_p\|H_{ss}\|_p\big)
 \le C\varepsilon^2(T^2+s^2T).
\]
In \eqref{eq:scalar}, $B_K-c=\varepsilon(B_h-h)$. Differentiating gives
\[
 \begin{aligned}
 -\frac{\nabla_\theta\Gamma_\varepsilon}{M\varepsilon}
 &=\frac{\nabla_\theta B_h}{c}
   -\frac{\varepsilon(B_h-h)}{c^2}\nabla h
   -\frac{\nabla_\theta\mathcal Q(H)}{M\varepsilon},\\
 -\frac{\partial_s\Gamma_\varepsilon}{M\varepsilon}
 &=\frac{\partial_s B_h}{c}
   -\frac{\partial_s\mathcal Q(H)}{M\varepsilon}.
 \end{aligned}
\]
For $C^2$ data, $B_h-h=O(s^2)$,
$\nabla_\theta B_h\to\nabla h$ and
$\partial_s B_h/s\to2\Delta h$ uniformly. Since $T=O(s)$,
\eqref{eq:rem} gives \eqref{eq:components} for both signs of
$\varepsilon$.

For $C^4$ data Lemma~\ref{lem:mom} gives
$\nabla_\theta B_h=\nabla h+s^2\nabla\Delta h+O(s^3)$.
On $|\nabla h|\le C_0s^2$ we have $T=O(s^2)$. Hence
$|\partial_s\mathcal Q(H)|\le C\varepsilon^2s^3$.
Equation \eqref{eq:mom} with $j=1$ proves \eqref{eq:fourgrad}.
\end{proof}

More generally, for $h\in C^4$ and all $\theta$, write
\[
 \Gamma_\varepsilon=-M/2-M\log c
          -M\varepsilon s^2\Delta h/c+R_\varepsilon .
\]
Since $R_\varepsilon=-M\varepsilon E_h/c+\mathcal Q(H)$,
Lemma~\ref{lem:mom} and \eqref{eq:rem} give
\[
 \begin{aligned}
 \sum_{j=0}^2s^j|\partial_s^jR_\varepsilon|
 &\le C\big(|\varepsilon|s^4L(s)+\varepsilon^2s^2\big),\\
 |\nabla_\theta R_\varepsilon|
 &\le C\big(|\varepsilon|s^3+\varepsilon^2s^2\big).
 \end{aligned}
\]
\subsection{Exclusion of critical points near the boundary}

\begin{corollary}\label{cor:collar}
Under either \eqref{eq:nonzero} or \eqref{eq:next}, take $g$ as
in Theorem~\ref{thm:degree} and put
$V_\varepsilon=-\nabla_a\Gamma_\varepsilon/(M\varepsilon)$.
There exist $s_0,\varepsilon_0>0$ such that
\[
 (1-t)V_\varepsilon(r\theta)+tG_{h,g}(\theta)\ne0
 \qquad (0\le t\le1,\ 0<s<s_0,\ 0<\varepsilon<\varepsilon_0).
\]
In particular, all critical parameters lie in a fixed compact
subset of $B^5$.
\end{corollary}

\begin{proof}
Write $V_\varepsilon=V_{\tan}+V_{\rm out}\theta$.
Since $ds/dr=-2/(1+r)^2$,
\[
 V_{\tan}=-\frac{\nabla_\theta\Gamma_\varepsilon}{rM\varepsilon},
 \qquad V_{\rm out}=-\frac{2}{(1+r)^2}
         \left(-\frac{\partial_s\Gamma_\varepsilon}{M\varepsilon}\right).
\]
Suppose the tangential component of the segment vanishes. By
\eqref{eq:components},
\[
 \left(t+\frac{1-t}{rc}\right)\nabla h=(1-t)o(1),
 \qquad c=1+\varepsilon h(\theta).
\]
The multiplier is bounded below by a positive constant.

Under \eqref{eq:nonzero}, $|\Delta h|$ is therefore bounded away
from zero for small $s$. Equation \eqref{eq:components} gives
$V_{\rm out}\Delta h<0$ for small $s$ and $\varepsilon$.
The two radial components have the same strict sign.

Under \eqref{eq:next}, the tangential error is $O(s^2)$, so
$|\nabla h|\le Cs^2$. The critical set is finite and the Hessian
is invertible at each of its points. The inverse function theorem
therefore gives a critical point $\theta_0$ with
\[
 |\theta-\theta_0|\le Cs^2,\qquad
 \Delta h(\theta)=\Delta h(\theta_0)+O(s^2).
\]
Choose $\tau>0$ so small that $g=\Delta h+\tau P_4h$ has the sign
of $\Delta h$ at each critical point where $\Delta h\ne0$.
At the others it has the sign of $P_4h$.
If $\Delta h(\theta_0)\ne0$, \eqref{eq:fourgrad} gives the sign
of $V_{\rm out}$ as $-\operatorname{sgn}\Delta h(\theta_0)$.
If $\Delta h(\theta_0)=0$, then $s\Delta h(\theta)=O(s^3)$,
and \eqref{eq:fourgrad} gives
\[
 -\frac{c\,\partial_s\Gamma_\varepsilon}{M\varepsilon s^3L(s)}
 =4P_4h(\theta_0)+o(1).
\]
The error is uniform since $\varepsilon/L(s)\le\varepsilon_0/L(s)$.
In either case
$V_{\rm out}g(\theta)<0$. The radial component of the segment
cannot vanish.
\end{proof}

\begin{remark}
At a Morse critical point $\theta_0$ with $\Delta h(\theta_0)\ne0$,
the Hessian at $s=0$ in the metric $ds^2+g_{\mathbb S^4}$ is
\[
 -\frac{M\varepsilon}{1+\varepsilon h(\theta_0)}
 \big(2\Delta h(\theta_0)\oplus D^2h(\theta_0)\big).
\]
The mixed derivatives vanish since $\partial_s\Gamma_\varepsilon(0,\theta)=0$.
For $\varepsilon>0$ the normal direction of the descending flow
is attracting precisely when $\Delta h(\theta_0)<0$. Its tangential
unstable space has dimension $4-m(h,\theta_0)$ \cite{Bahri}.
When $\Delta h(\theta_0)=0$ the normal Hessian vanishes.
Formula \eqref{eq:edgefour} gives the next term, and \eqref{eq:fourgrad}
fixes the radial sign along the tangential zeros if $P_4h(\theta_0)\ne0$.
\end{remark}

\section{Degree and applications}\label{sec:degree}

\subsection{The sign of the normal block}

For $0<R<1$, $0<\rho<\delta_0$, set
\[
 \mathcal O_{R,\rho}=
 \{T_a z: |a|<R,\ z\in N_0,\ \|z\|_{H^2}<\rho\}.
\]
Lemma~\ref{lem:slice} gives continuous coordinates
$\phi\mapsto(\mathfrak a(\phi),T_{-\mathfrak a(\phi)}\phi)$ on
$\mathcal U_{\delta_0}$. Hence $\mathcal O_{R,\rho}$ is open.
It is bounded since $m_a$ and $C_a$ are bounded for $|a|\le R$.
Moreover,
\[
 \overline{\mathcal O_{R,\rho}}=
 \{T_a z: |a|\le R,\ z\in N_0,\ \|z\|_{H^2}\le\rho\}.
\]
Indeed, if $\phi_j=T_{a_j}z_j\to\phi$ in $H^2$, take $a_j\to a$ along
a subsequence. Strong continuity and local boundedness of $C_{-a}$ give
\[
 z_j-T_{-a}\phi=C_{-a_j}(\phi_j-\phi)+T_{-a_j}\phi-T_{-a}\phi
 \longrightarrow0\quad\text{in }H^2 .
\]
Conversely, $T_{ta}(tz)\to T_a z$ as $t$ increases to one.
By uniqueness the boundary consists of the two faces
$|a|=R$ and $\|z\|_{H^2}=\rho$.

\begin{proposition}\label{prop:LS}
Let $K\in C^2$ be as in Proposition~\ref{prop:graph}. Assume
\[
 \sup_{|a|\le R}\|z_K(a)\|_{H^2}<\rho/2,\qquad
 \nabla\Gamma_K(a)\ne0\quad\text{for }|a|=R.
\]
Then $\mathcal F_K$ has no boundary zeros and
\begin{equation}\label{eq:LS}
 \deg_{\mathrm{LS}}(\mathcal F_K,\mathcal O_{R,\rho},0)
 =-\deg_{\mathrm B}(\nabla\Gamma_K,B_R^5,0).
\end{equation}
The reduced critical set need not be discrete.
\end{proposition}

\begin{proof}
For $g=\widehat K_a$ and $\|z\|_{H^2}=\rho$,
\eqref{eq:normalgap} gives
\[
 \|\mathfrak N(g,z)\|_{N_0'}\ge
 c_1\big(\rho-\|z_K(a)\|_{H^2}\big)\ge c_1\rho/2 .
\]
On the other face a zero must lie on the normal graph by
\eqref{eq:normal}. Proposition~\ref{prop:graph} would then give
$\nabla\Gamma_K(a)=0$ at $|a|=R$. Thus the degree is defined.

Let $D$ be an open neighborhood of the reduced critical set with
$\overline D\subset B_R^5$. Choose a smooth cutoff $\chi$ supported
in $B_R^5$, equal to one near $\overline D$. Then
\[
 d_1=\min_{\overline{B_R^5}\setminus D}|\nabla\Gamma_K|>0.
\]
By Sard's theorem choose a regular value $p$ of the $C^1$ map
$\nabla\Gamma_K$ so small that $\psi(a)=-\chi(a)p\cdot a$ satisfies
$\|\nabla\psi\|_\infty<d_1/2$. All critical points of $\Gamma_K+\psi$
in $\overline{B_R^5}$ lie in $D$, where $\nabla\Gamma_K(a)=p$
at each such point. They are nondegenerate and finite in number
by compactness.

For $0\le t\le1$ put
\[
 \mathcal E_{K,t}(\phi)=\mathcal E_K(\phi)+t\psi(\mathfrak a(\phi)),
 \qquad \mathcal F_{K,t}=\nabla_{H^2}\mathcal E_{K,t}.
\]
On each fiber $\mathfrak a(T_a z)=a$. Thus for $y\in N_0$,
\[
 \mathcal E_{K,t}'(T_a z)[C_a y]=\mathfrak N(\widehat K_a,z)[y],
 \qquad
 \mathcal E_{K,t}(\Phi_K(a))=\Gamma_K(a)+t\psi(a).
\]
The normal equation is unchanged, and \eqref{eq:split} gives
\[
 \mathcal F_{K,t}(\phi)=0
 \quad\Longleftrightarrow\quad
 \phi=\Phi_K(a),\qquad \nabla(\Gamma_K+t\psi)(a)=0
\]
with $a=\mathfrak a(\phi)$ on the closed tube. The lower bound on the
normal face holds for all $t$. On the parameter face the perturbation
vanishes in a neighborhood. Neither face contains a zero.

To verify compactness, differentiate the moment equations of
Lemma~\ref{lem:slice}. With $a=\mathfrak a(\phi)$,
\[
 D\mathfrak a(\phi)=-(D_aF)^{-1}D_\phi F,\qquad
 D_\phi F(a,\phi)[u]=\int u(\xi)\tau_a(\xi)J_a(\xi)\,d\xi .
\]
Let $Y_i(a)$ be the $H^2$ Riesz representative of component $i$
of $D_\phi F$. It depends continuously on $a\in\overline{B_R^5}$.
Writing $w(\phi)=-[(D_aF)^{-1}]^T\nabla\psi(a)$, we get
\[
 \nabla_{H^2}(\psi\circ\mathfrak a)(\phi)
 =\sum_{i=1}^5 w_i(\phi)Y_i(a),\qquad
 |w(\phi)|\le\frac{5}{bA}\|\nabla\psi\|_\infty
\]
by \eqref{eq:matrixinverse}. The sum ranges over a relatively compact set by continuity in
$(a,w)$ and the bounds on $a,w$. Thus \eqref{eq:F} gives an
admissible homotopy of compact perturbations of the identity.

At a zero $\phi=\Phi_K(a)$ of $\mathcal F_{K,1}$ let
$Q=\mathcal E_{K,1}''(\phi)$. Differentiate the unchanged normal
identity as in Proposition~\ref{prop:graph}. The term involving the
derivative of $C_a y$ vanishes because $\mathcal E_{K,1}'(\phi)=0$.
For $u\in\mathbb R^5$ and $y\in N_0$, the splitting \eqref{eq:split}
therefore yields
\[
 Q[D\Phi_K(a)u+C_a y,D\Phi_K(a)u+C_a y]
 =D^2(\Gamma_K+\psi)(a)[u,u]+\mathcal A[y,y],
\]
where $\mathcal A=D_z\mathfrak N(\widehat K_a,z_K(a))$.
The first block is invertible since $p$ is a regular value. The normal block
is invertible with one negative direction by \eqref{eq:relbound}.
The derivative of $\mathcal F_{K,1}$ is a self-adjoint compact
perturbation of the identity.
The local degree at $\phi$ is
\[
 (-1)^{1+\operatorname{ind}(D^2(\Gamma_K+\psi)(a))}
 =-\operatorname{sgn}\det D^2(\Gamma_K+\psi)(a)
\]
by the Leray--Schauder formula \cite{Deimling}. Summing these signs gives
\[
 \begin{aligned}
 \deg_{\mathrm{LS}}(\mathcal F_K,\mathcal O_{R,\rho},0)
 &=\deg_{\mathrm{LS}}(\mathcal F_{K,1},\mathcal O_{R,\rho},0)\\
 &=-\deg_{\mathrm B}(\nabla(\Gamma_K+\psi),B_R^5,0)\\
 &=-\deg_{\mathrm B}(\nabla\Gamma_K,B_R^5,0).
 \end{aligned}
\]
Both homotopies are admissible by the boundary estimates above.
\end{proof}

\subsection{The boundary degree}

\begin{lemma}\label{lem:sphere}
Let $h\in C^2$ be Morse. Suppose $g$ is continuous and nonzero at
every critical point of $h$. Then $\deg(G_{h,g}/|G_{h,g}|)$ equals
\eqref{eq:sum}.
\end{lemma}

\begin{proof}
Approximate $g$ uniformly by a smooth function with the same signs
on the critical set. Linear interpolation preserves these signs.
The tangential component can vanish only on this set, so the degree
is unchanged. We may take $g$ smooth.

On $1\le r\le2$ set
\[
 W(r\theta)=\nabla h(\theta)+[C(r-1)-g(\theta)]\theta,
 \qquad C>\|g\|_\infty .
\]
On the outer boundary $W\cdot\theta>0$, so its degree is one.
On the inner boundary $W=G_{h,g}$.
The zeros are given by $\nabla h(\theta)=0$,
$g(\theta)>0$ and $r=1+g(\theta)/C$. In the same radial and
tangential frames in domain and target, the derivative is block
triangular with diagonal blocks $C$ and $r^{-1}D^2h(\theta)$.
Hence
\[
 1-\deg(G_{h,g}/|G_{h,g}|)
    =\sum_{\nabla h=0,\,g>0}(-1)^{m(h,\theta)} .
\]
The sum over all critical points is $\chi(\mathbb S^4)=2$.
\end{proof}

\begin{proof}[Proof of Theorem~\ref{thm:degree}]
Proposition~\ref{prop:entry} gives \eqref{eq:all} and places every
solution on the normal graph. For $K_\varepsilon=1+\varepsilon h$
under \eqref{eq:nonzero} or \eqref{eq:next}, take $s_c=s_0/2$ from
Corollary~\ref{cor:collar} and $R=(1-s_c)/(1+s_c)$.
All critical parameters satisfy $|a|<R$. Fix $0<\rho<\delta_0$.
By \eqref{eq:normalbound}, $\sup_a\|z_{K_\varepsilon}(a)\|_{H^2}<\rho/2$
for small $\varepsilon>0$. Thus $\mathcal O=\mathcal O_{R,\rho}$
contains the full solution set, the continuous image under
$\Phi_{K_\varepsilon}$ of the compact critical set in $\overline{B_R^5}$.

Proposition~\ref{prop:LS} gives \eqref{eq:LS}, with a minus sign
from the negative normal direction. Since $V_\varepsilon=-\nabla\Gamma_\varepsilon/(M\varepsilon)$
and the parameter dimension is five, we obtain
\[
 \begin{aligned}
 \deg_{\mathrm{LS}}(\mathcal F_{K_\varepsilon},\mathcal O,0)
 &=-\deg_{\mathrm B}(\nabla\Gamma_\varepsilon,B_R^5,0)
  =\deg_{\mathrm B}(V_\varepsilon,B_R^5,0)\\
 &=\deg\left(\theta\mapsto
       \frac{V_\varepsilon(R\theta)}{|V_\varepsilon(R\theta)|}\right).
 \end{aligned}
\]
Normalize the homotopy of Corollary~\ref{cor:collar} on $|a|=R$.
This proves \eqref{eq:degree}. Lemma~\ref{lem:sphere} gives
\eqref{eq:sum}. Nondegenerate solutions are isolated and hence
finite in number by compactness. The derivative of
$\mathcal F_{K_\varepsilon}$ is the Hessian in the $H^2$ metric,
so each local degree is $(-1)^{\operatorname{ind}(\phi)}$.
Additivity gives the signed count and the lower bound.
\end{proof}

\subsection{Quadratic and linear coefficients}

\begin{proof}[Proof of Corollary~\ref{cor:quadratic}]
Let $h(\theta)=\theta^TD\theta$ with $\operatorname{tr}D=0$. Then
\[
 \Delta h=-10h,\qquad
 \nabla h=2(D\theta-h\theta).
\]
A common zero would give $D\theta=0$. Thus \eqref{eq:nonzero} holds
even if eigenvalues are repeated.

By the Funk--Hecke formula, $A^{-1}\mathcal H_h(r\theta)=\beta(r)h(\theta)$.
The function $r\mapsto J_{r\theta}$ is analytic for $|r|<1$,
locally uniformly in $\xi$. Since $h$ is even, $\beta$ is even
and analytic. We have
\[
 J_a=1+8a\cdot\xi-8|a|^2+40(a\cdot\xi)^2+O(|a|^3),
 \qquad \int h(\xi)(a\cdot\xi)^2\,d\mu=2a^TDa/35 .
\]
Integrating the series term by term gives
\[
 \beta(r)=\tfrac{16}{7}r^2+O(r^4),\qquad
 \beta'(r)=\tfrac{32}{7}r+O(r^3),\qquad
 D^2\mathcal H_h(0)=\tfrac{32A}{7}D.
\]

To determine the sign of $\beta'$, differentiate \eqref{eq:bubble}
in $a$. With $B=1-|a|^2$ and $L=1-2a\cdot\xi+|a|^2$,
\[
 \nabla_a\log J_a=8\left(\frac{\xi-a}{L}-\frac aB\right),
 \qquad
 \Delta_a\log J_a=-\frac{40}{B}-\frac{16|a|^2}{B^2}-\frac{24}{L}.
\]
Using $|\xi-a|^2=L$ gives
$B\Delta_aJ_a+6a\cdot\nabla_a J_a=0$.
Integrate against $h$ and use $\Delta h=-10h$ to obtain
\[
 \left(\frac{r^4}{(1-r^2)^3}\beta'(r)\right)'
 =\frac{10r^2}{(1-r^2)^3}\beta(r).
\]
Both $\beta$ and $\beta'$ are positive near zero.
As long as $\beta>0$, integration from zero gives $\beta'>0$.
Thus both remain positive on $(0,1)$.
A nonzero critical point of $\mathcal H_h$ would require
$h(\theta)=0=\nabla h(\theta)$, which is impossible.

By Proposition~\ref{prop:entry} and Corollary~\ref{cor:collar},
every solution has a parameter in a fixed compact ball.
Theorem~\ref{thm:branch} gives a unique nondegenerate branch near
zero. Its index is $1+n_+(D)$ by \eqref{eq:branch}.
Outside this neighborhood in the compact ball,
$|\nabla\mathcal H_h|$ has a positive lower bound. By
\eqref{eq:interior} there are no other critical parameters for
small $\varepsilon>0$. Thus the solution is unique among all
$H^2$ solutions. Antipodal symmetry gives $\phi_\varepsilon(\xi)
=\phi_\varepsilon(-\xi)$.
Its unique nearest parameter satisfies $a=-a$. Hence $a=0$ and
$\phi_\varepsilon=Z(1+\varepsilon h)$.

Put $v=DZ(1)[h]$. Differentiating \eqref{eq:Z} gives, for $y\in N_0$,
\[
 \langle\mathcal L_0 v,y\rangle
 =\kappa_\alpha\int y(\mu_0h+\mathcal R_\alpha h)\,d\xi
 =6b(1+r_2)\int yh\,d\xi .
\]
By \eqref{eq:spec}, $v=A_\alpha h$. Thus
$\phi_\varepsilon=\varepsilon v+O_{H^2}(\varepsilon^2)$.
Also $(-1)^{1+n_+(D)}=(-1)^{5-n_+(D)}=\operatorname{sgn}\det D$.
\end{proof}

On this branch take $g=1+\varepsilon h$ and $z=Z(g)$. Then
\[
 \frac{d}{d\varepsilon}\mathcal E_*(g)
 =-\kappa_\alpha\mathcal B_\alpha(he^z,ge^z).
\]
Substitute $z=\varepsilon A_\alpha h+O_{H^2}(\varepsilon^2)$
and use $\overline h=0$ and $\mathcal R_\alpha h=\mu_0r_2h$. Integration yields
\[
 \mathcal E_{1+\varepsilon h}(\phi_\varepsilon)+M/2
 =-3b\varepsilon^2\big(r_2+(1+r_2)A_\alpha\big)\int h^2\,d\xi
    +O_{\alpha,D}(\varepsilon^3).
\]

For $D=\operatorname{diag}(-4,-3,-2,-1,10)$, the solution has index
two. The only critical points with $\Delta h<0$ are $\pm e_5$,
both of index four. Formula \eqref{eq:sum} gives $-1+2=1$,
in agreement with the local degree.

For $h=\xi_5$ the degree is zero. In fact \eqref{eq:kw} with
$X=\nabla h$ gives
\[
 0=\mathcal B_\alpha((1-\xi_5^2)e^\phi,K_\varepsilon e^\phi)
\]
whenever $\varepsilon\ne0$ and $K_\varepsilon>0$.
The integrand is positive almost everywhere. There is no solution.

\subsection{A critical point with zero Laplacian}

Take $t=\xi_5$ and
\[
 h(\xi)=f(t)+4\xi_1^2,\qquad
 f(t)=t+\frac1{2(3-2t)}.
\]
We have $f'(t)=1+(3-2t)^{-2}>0$ and $f''(t)=4(3-2t)^{-3}\le4$.
At $e_5$ the Hessian has eigenvalues $6,-2,-2,-2$.
In particular $\Delta h(e_5)=0$.
For a zonal function, $\Delta f=(1-t^2)f''-4tf'$.
Since $\xi_1^2-1/5\in\mathcal H_2$,
\[
 P_4h(e_5)=24(f''(1)+f'(1))-96=48.
\]
The south pole is a nondegenerate minimum. At any other critical
point $8\xi_1e_1+f'(t)e_5$ is a multiple of $\xi$.
Thus the remaining critical points are
\[
 \pm\sqrt{1-t_*^2}\,e_1+t_*e_5,\qquad f'(t_*)=8t_* .
\]
There is exactly one such $t_*\in(0,1)$ since $f''-8<0$.
The Hessian has three eigenvalues $-8$ and one eigenvalue
$(1-t_*^2)(f''(t_*)-8)<0$. These two maxima contribute to
\eqref{eq:sum}, giving degree $-1+2=1$.

For $-h$, the south pole is a maximum. The north pole has index one,
zero Laplacian and $P_4(-h)(e_5)=-48$. It contributes $-1$.
The degree is $-1+1-1=-1$. Thus both perturbations have solutions.
Omitting the north pole in the second calculation would give zero.

\subsection{Euclidean solutions}

\begin{corollary}
Let $k_\varepsilon=1+\varepsilon h\circ S$ with $h$ satisfying
\eqref{eq:nonzero} or \eqref{eq:next}. For every sufficiently small
$\varepsilon>0$, each solution of \eqref{eq:R4} in $\mathcal X$ has the form
\[
 u_\varepsilon=U_{\lambda_\varepsilon,\zeta_\varepsilon}
                +\psi_\varepsilon,\qquad
 \|\psi_\varepsilon\circ S^{-1}\|_{H^2(\mathbb S^4)}
     +\|\psi_\varepsilon\|_\infty\le C\varepsilon.
\]
The parameters belong to a fixed compact subset of
$(0,\infty)\times\mathbb R^4$. The same conclusions hold on the
interior branches of Theorem~\ref{thm:branch}.
The solution is classical. For $0<\gamma<\min\{4-\alpha,1\}$,
the remainder on the sphere extends across the pole in $C^{5,\gamma}$
if $h\in C^2$ and in $C^{7,\gamma}$ if $h\in C^4$. It is smooth for
smooth $h$. Local uniqueness, nondegeneracy and the Morse index
are preserved in the transported space.
\end{corollary}

\begin{proof}
Apply Lemma~\ref{lem:plane} and \eqref{eq:family}--\eqref{eq:conversion}.
The parameter bounds follow from Corollary~\ref{cor:collar} or
$a_\varepsilon\to a_*$. The error estimate is \eqref{eq:all}.
Use $\psi_\varepsilon\circ S^{-1}=\phi_\varepsilon-m_{a_\varepsilon}$
and Lemma~\ref{lem:reg} with $h\in C^{k-1,\beta}$ for $h\in C^k$,
$k=2,4$ and every $\beta<1$.
The affine isometry $\phi\mapsto U+\phi\circ S$ gives
\[
 \widetilde{\mathcal E}_k''(u)[v\circ S,w\circ S]
 =\mathcal E_K''(\phi)[v,w].
\]
This proves the assertions in $\mathcal X$.
\end{proof}

For general $K_j\to1$ as in Theorem~\ref{thm:quant}, \eqref{eq:volume}
and \eqref{eq:pull} transport the two limiting masses to
$(C_{\mathrm E}/2)^4 A$ and $M$, respectively, on
$\mathbb R^4\cup\{\infty\}$. Concentration at $p=-e_5$ corresponds
to concentration at infinity.

\section*{Statements and declarations}

\noindent\textbf{Funding.}
This work was supported by the National Natural Science Foundation of China
(grant nos. 12371121 and 12671143) and the Fundamental Research Funds for
the Central Universities (grant no. SWU-KF26002).

\medskip
\noindent\textbf{Competing interests.}
The authors declare that they have no competing interests.

\medskip
\noindent\textbf{Data availability.}
No datasets were generated or analyzed in this study.

\medskip
\noindent\textbf{Declaration of generative AI use.}
The authors used ChatGPT (OpenAI) to revise the exposition and
check intermediate arguments. The authors take full responsibility
for the content of the manuscript.

\end{document}